\documentclass[11pt,a4paper,reqno]{amsart}%

\usepackage{amsfonts}
\usepackage{amsmath}
\usepackage{amssymb}
\usepackage{graphicx}%

\usepackage{tikz}

\usepackage[margin=24mm]{geometry}

\usepackage{multirow}
\usepackage{array}

\usepackage[colorlinks, linkcolor=blue,  citecolor=blue, urlcolor=blue, bookmarks=false]{hyperref}%
\hypersetup{pdfstartview=FitH}
\usepackage{url}
\usepackage{xspace}

\usepackage{dsfont}

\usepackage{verbatim}
\usepackage{alltt}
\usepackage{graphicx}
\graphicspath{{../figures/}{../figuresOld/}}

\newtheorem{theorem}{Theorem}

\newtheorem{definition}{Definition}

\newtheorem{lemma}{Lemma}

\newtheorem{proposition}{Proposition}
\newtheorem{remark}{Remark}

\numberwithin{equation}{section}

\def\XXint#1#2#3{{\setbox0=\hbox{$#1{#2#3}{\int}$}
     \vcenter{\hbox{$#2#3$}}\kern-.5\wd0}}

\let\originalleft\left
\let\originalright\right
\renewcommand{\left}{\mathopen{}\mathclose\bgroup\originalleft}
\renewcommand{\right}{\aftergroup\egroup\originalright}

\renewcommand{\ref}[1]{\autoref{#1}}

\AtBeginDocument{

}

\usepackage{enumitem}

\setlist[description]{align=right, labelwidth=2cm, leftmargin=!, font=\normalfont\bfseries}

\begin{document}
\title[A contraction criterion for monotone measure-preserving maps]{A contraction criterion for monotone measure-preserving maps via convex-order projection}
\author{Yuanlong Ruan}
\thanks{Copyright \copyright~2026 The Author. All rights reserved.}
\address{Beihang University, Beijing, China}


\date{\today}

\begin{abstract}
In this article, we prove a criterion for the monotone measure-preserving map between two probability densities to be a contraction without moment assumptions, extending the well-known Caffarelli's contraction theorem to the fat tail regime. The criterion yields a sharp matrix bound for negative power densities. Existence of contracting maps transporting to and from Student distributions are also established.
\end{abstract}

\maketitle

\section{Introduction and main results}

\label{section:intro}

When can we tell from two densities that the monotone transport map
\cite{mccann1995existence} between them is a contraction? Caffarelli's
contraction theorem \cite[Theorem~11]{caffarelli2000monotonicity} answers this
question for a Gaussian and a log-concave perturbation of it. However, the
logarithmic curvature comparison there breaks down even for the Student
density that is proportional to $1+\left\vert x\right\vert ^{2}$. We refer to
\cite{kolesnikov2011mass} for short survey. In the effort to extend the reach
of Caffarelli's contraction, entropic approach has been developed
\cite{fathi2020proof}. Particularly \cite{gozlan2025global} has targeted more
general marginal families\ and global regularities. In a recent work, Gozlan
\cite{gozlan2026presenting} presented another proof of Caffarelli's theorem
via forward projection in the convex order. The forward projection approach
uses a different technique from previous works and suggests a hidden reusable
property that we uncover in this article. In particular, in
Theorem~\ref{theorem:ratio} we provide a ratio criterion that applies to a
large family of negative power densities including Student distributions.
Sharp matrix bounds for the derivatives of the transport maps are given in
Theorem \ref{theorem:matrix}.

Gozlan and Sylvestre \cite[Section 4]{gozlan2025global} controls chord
differences of the two negative log densities separately, whereas we use
translated ratio method. Both cover a large family of marginals beyond the
original Caffarelli's setting, but we have put our attention towards
distribtions that tend to be fat in their tails, such as Student targets or
the targets addressed in \cite[Theorems 1.2 and 3.2]{carlier2024optimal}.
These fat tail distributions might not have finite second moments.

\textbf{Notations}. Throughout, we consider Borel probability measures on
$\mathbb{R}^{d}$ with $d\geqslant1,$ norm $\left\vert x\right\vert $ and open
balls $B(x,r)$ of radius $r>0$. We write $\left\vert E\right\vert $ for
Lebesgue measure of a Borel set $E$. For scalar functions $g$,
$\operatorname{Lip}\left(  g\right)  $ denotes the \textit{least} Lipschitz
constant. We write $DT$ for the derivative of a map $T:\mathbb{R}^{d}
\mapsto\mathbb{R}^{d}$ and $D^{2}V$ for the Hessian of a scalar function $V$,
wherever these derivatives exist.

Throughout, a matrix $H>0$ means that $H$ is a real symmetric positive
definite matrix. For such $H,$ we let
\[
h_{H}(x)=\frac{1}{2}x^{\mathsf{T}}Hx.
\]
We write $I$ for the identity matrix and denote the inverse of $H$ by
$\operatorname{inv}(H)$. We denote the positive definite square root by
$H^{1/2}$, the largest eigenvalue by $\lambda_{\max}(H)$ and the Euclidean
operator norm by $\Vert\cdot\Vert$. For any symmetric matrix $A,B$, we write
$A\leqslant B$ if $h_{A}\leqslant h_{B}$ on $\mathbb{R}^{d}$.

\subsection{A contraction criterion for monotone transport maps}

\begin{definition}
[Monotone transport map]\label{def:monotone-transport}For an absolutely
continuous source $\mu$ and any target $\nu$, McCann's theorem \cite[Main
Theorem, p.~310]{mccann1995existence} guarantees the existence a convex
gradient $T$, uniquely determined $\mu$-almost everywhere, such that
$T_{\#}\mu=\nu$. We call $T$ the \textbf{monotone transport map}. When both
marginals have finite second moments, then $T$ is the Brenier optimal
transport map that minimizes quadratic Wasserstein cost \cite[Theorem~2.12]
{villani2021topics}.
\end{definition}

\begin{definition}
[Contraction]For a map $T:\mathbb{R}^{d}\mapsto\mathbb{R}^{d},$ denote by
$\operatorname{Lip}(T)$ the least constant $L\geqslant0$ such that
\[
\left\vert T\left(  x\right)  -T\left(  y\right)  \right\vert \leqslant
L\left\vert x-y\right\vert ,\text{ }\forall x,y\in\mathbb{R}^{d}.
\]
$\operatorname{Lip}(T)=\infty$ if no such constant exists. A map $T$ is a
contraction if $\operatorname{Lip}(T)=1$, called $1$-Lipschitz.
\end{definition}

For maps given almost everywhere we use their Lipschitz representatives
whenever they exist. A contraction $T$ with $T_{\#}\mu=\nu$ sends $B(x,r)$
into $B(T(x),r)$. For continuous densities, dividing $\mu(B(x,r))\leqslant
\nu(B(T(x),r))$ by $\left\vert B(x,r)\right\vert $ and letting $r\rightarrow0$
shows that $f_{\mu}(x)\leqslant f_{\nu}(T(x))$ whenever $T(x)$ lies in the
interior of the target domain. At points with displacement $u=x-T(x)$, the
density on the right is $f_{\nu}(x-u)$. This simply observation suggests we
consider the ratio criterion involving $\left(  \ref{eq:region}\right)  .$

\begin{theorem}
\label{theorem:ratio}Fix $d\geqslant1$. Let
\[
d\mu=f_{\mu}dx,\qquad d\nu=f_{\nu}dy,
\]
where $f_{\mu},$ $f_{\nu}$ are probability densities, positive and continuous
on $\mathbb{R}^{d}$ and a nonempty open convex set $\Omega\subset
\mathbb{R}^{d}$, respectively, with $f_{\nu}=0$ outside $\Omega$. For
$u\in\mathbb{R}^{d}$ let
\begin{equation}
R_{u}\left(  x\right)  =\frac{f_{\mu}\left(  x\right)  }{f_{\nu}\left(
x-u\right)  },\text{ }\forall x\in u+\Omega,\qquad D_{u}=\left\{  x\in
u+\Omega:R_{u}\left(  x\right)  <1\right\}  . \label{eq:region}
\end{equation}
Suppose that for every $u$ the set $D_{u}$ is convex if it is nonempty and, if
$d\geqslant2$, the function
\begin{equation}
x\mapsto\frac{1}{1-\left[  R_{u}(x)\right]  ^{1/\left(  d-1\right)  }}
\label{eq:test}
\end{equation}
is convex on $D_{u}$. Then the monotone transport map from $\mu$ to $\nu$ has
a $1$-Lipschitz representative which is the gradient of a convex $C^{1}$ function.
\end{theorem}

\begin{remark}
Theorem \ref{theorem:ratio} does not assume finite moments.
\end{remark}

\subsection{Sharp bounds for negative powers and Student distributions}

\label{section:sharpresults}

Fix $d\geqslant1$, $p,q>0$ and symmetric positive definite matrices $A,B$ on
$\mathbb{R}^{d}$. Let $\Omega\subset\mathbb{R}^{d}$ be a nonempty open convex
set. Let $P,Q$ be finite positive functions on $\mathbb{R}^{d},\Omega$,
respectively. We consider probabilities with Lebesgue densities
\begin{equation}
d\mu(x)=P(x)^{-p}dx,\qquad d\nu(y)=Q(y)^{-q}dy. \label{eq:laws}
\end{equation}
The target density is zero outside $\Omega$, and the domain $\Omega$ may vary with
$\nu$. We require
\begin{equation}
h_{A}-P\ \text{convex on }\mathbb{R}^{d},\qquad Q-h_{B}\ \text{convex on
}\Omega. \label{eq:potentials}
\end{equation}
We denote the respective source and target classes by $\mathcal{S}_{p}(A)$ and
$\mathcal{T}_{q}(B)$, and let
\[
\mathcal{C}_{p,q}(A,B)=\mathcal{S}_{p}(A)\times\mathcal{T}_{q}(B),\qquad
\mathcal{C}_{p}(A,B)=\mathcal{C}_{p,p}(A,B).
\]

Throughout, membership of a pair $(\mu,\nu)$ in $\mathcal{C}_{p,q}(A,B)$
specifies $P,Q,\Omega$ by $\left(  \ref{eq:laws}\right)  \left(
\ref{eq:potentials}\right)  $. We will call $P,Q$ the\textit{ roots}
associated with $\mu,\nu$ respectively.

The source condition in $\left(  \ref{eq:potentials}\right)  $ forces
\begin{equation}
2p>d. \label{eq:2p-greater-than-d}
\end{equation}
Indeed, rearranging the subdifferential inequality of the finite convex
function $h_{A}-P$ at zero with slope $-b\in\partial\left(  h_{A}-P\right)
\left(  0\right)  $ yields
\[
P\left(  x\right)  \leqslant P\left(  0\right)  +b\cdot x+h_{A}\left(
x\right)  .
\]
Since $2b\cdot x\leqslant\left\vert b\right\vert ^{2}+\left\vert x\right\vert
^{2}$ and $2h_{A}\left(  x\right)  \leqslant\lambda_{\max}\left(  A\right)
\left\vert x\right\vert ^{2},$ there is some $K>0$ such that
\[
P\left(  x\right)  \leqslant P\left(  0\right)  +b\cdot x+h_{A}\left(
x\right)  \leqslant K\left(  1+\left\vert x\right\vert ^{2}\right)  .
\]
So outside the unit ball the density $P(x)^{-p}$ is therefore at least
$(2K)^{-p}|x|^{-2p}$. Its integral dominates a positive multiple of $\int
_{1}^{\infty}r^{d-1-2p}dr$, which is finite only for $2p>d$. The target domain
may be bounded, so the same restriction need not hold for $q$.

To motivate the connection between negative power densities and Student distributions,
fix $2p>d,$ $H>0$, take $p=q$ and $A=B=H$ in $\left(  \ref{eq:potentials}
\right)  $. We briefly show that the intersection $\mathcal{S}_{p}
(H)\cap\mathcal{T}_{p}(H)$ contains only Student distributions that are tranlations of
each other.

Suppose $f$ is a density in $\mathcal{S}_{p}(H)\cap\mathcal{T}_{p}(H).$
Implicitly $\Omega=\mathbb{R}^{d}$, thus $f$ is positive, continuous
everywhere. Both $f^{-1/p}-h_{H}$ and its negative are convex by $\left(
\ref{eq:potentials}\right)  $. Hence $f^{-1/p}-h_{H}$ is a linear function,
say $b\cdot x+c$ with $b\in\mathbb{R}^{d}$ and $c\in\mathbb{R}$. By completing
square,
\[
f(x)^{-1/p}=h_{H}(x)+b\cdot x+c=h_{H}(x-m)+c-h_{H}(m),
\]
where $m=-\operatorname{inv}(H)b.$ The minimum $c-h_{H}(m)$ is positive. Write
$a=c-h_{H}(m)>0,$ then $f(x)=\left(  a+h_{H}(x-m)\right)  ^{-p}.$ Since the
integral of $f$ is $1$ and translation does not change its integral, we obtain
\begin{equation}
1=\int_{\mathbb{R}^{d}}(a+h_{H}(x))^{-p}dx=a^{d/2-p}a_{p}(H)^{p-d/2}=\left(
\frac{a_{p}(H)}{a}\right)  ^{p-d/2},\label{eq:studentmass}
\end{equation}
Here we substituted $x=\sqrt{a}z$ which yields $dx=a^{d/2}dz$ and
$a+h_{H}(x)=a(1+h_{H}(z))$, and
\begin{equation}
a_{p}(H)=\left(  \int_{\mathbb{R}^{d}}\left(  1+h_{H}\left(  z\right)
\right)  ^{-p}dz\right)  ^{2/(2p-d)}.\label{eq:student-aH}
\end{equation}
Equation $\left(  \ref{eq:studentmass}\right)  $ implies the finiteness of
$a_{p}(H).$ The identifies $a=a_{p}(H).$ Let $k=2p-d.$ The density $f^{-1/p}$
equals
\[
a_{p}(H)^{-p}\left(  1+\frac{(x-m)^{\mathsf{T}}\operatorname{inv}(\Sigma
_{H})(x-m)}{k}\right)  ^{-(d+k)/2},
\]
where
\begin{equation}
\Sigma_{H}=\frac{2a_{p}(H)}{k}\operatorname{inv}
(H).\label{eq:studentparameters}
\end{equation}
So $f^{-1/p}$ is the density of the multivariate Student distribution
\cite[(2.159)]{bishop2006pattern} with $m$ being the location, $k$ the degrees
of freedom and $\Sigma_{H}$ the scale matrix. Conversely, define the density
$\tau_{p,H}$ as follows,
\begin{equation}
d\tau_{p,H}(x)=(a_{p}(H)+h_{H}(x))^{-p}dx.\label{eq:minimum}
\end{equation}
Then every translate of $\tau_{p,H}$ satisfies both conditions in $\left(
\ref{eq:potentials}\right)  $. Therefore, the intersection $\mathcal{S}
_{p}(H)\cap\mathcal{T}_{p}(H)$ is identified with all translations of
$\tau_{p,H}.$

With $H$ fixed, transportion to and from $\tau_{p,H}$ have similar form in
$\left(  \ref{eq:region}\right)  $. For $(\mu,\nu)\in\mathcal{C}_{p}\left(
H,H\right)  $ with roots $P,Q$ and target domain $\Omega,$ the set $D_{u}$ is
a convex set. For $d\geqslant2$, however, $\left(  \ref{eq:test}\right)  $
involves $\left(  Q\left(  x-u\right)  /P\left(  x\right)  \right)
^{p/(d-1)}$ whose convexity needs careful treatment through a transformation
function $\left(  \ref{eq:compose}\right)  $\ in Sectrion \ref{section:powers}
, this is where we require $p\geqslant d-1$.

The following theorem includes weak limits of targets. Lemma~\ref{lemma:limit}
will allow us to pass the contraction bound to such limits.

\begin{theorem}
\label{theorem:studentcontraction}Fix $d\geqslant1$, $2p>d$ and matrix $H>0$.
Use the classes $\mathcal{S}_{p}(H),\mathcal{T}_{p}(H)$ of
Section~\ref{section:sharpresults} and the distribution $\left(  \ref{eq:minimum}
\right)  $.

\begin{enumerate}
\item For every $\mu\in\mathcal{S}_{p}(H)$ the monotone transport map from
$\mu$ to $\tau_{p,H}$ is a contraction.

\item If $p\geqslant d-1$, the monotone transport map from any $\mu
\in\mathcal{S}_{p}(H)$ to any probability in the weak closure of
$\mathcal{T}_{p}(H)$ is a contraction.
\end{enumerate}
\end{theorem}

\subsection{The sharp matrix bound for equal powers}

Fix $d\geqslant1$, $2p>d$ and $A,B>0$. In the case of equal power $p=q,$ we
obtain sharp uniform matrix bound for the transport between negative power marginals.

Let $\tau_{p,A}$, $\tau_{p,B}$ denote the densities in $\left(
\ref{eq:minimum}\right)  $\ with $H$ replaced with $A,B$ respectively.\ Since
$\tau_{p,A}\in\mathcal{S}_{p}(A),$ $\tau_{p,B}\in\mathcal{T}_{p}(B),$ any
uniform bound for $\mathcal{C}_{p}(A,B)$ must apply to the pair $(\tau
_{p,A},\tau_{p,B})$. So this pair will be used as the baseline for deriving
the class uniform matrix bound. A useful step in dealing with the transport
between $\tau_{p,A}$ and $\tau_{p,B}$ involves a map that connects two
quadratic forms. The change of quadratic form requires solve the equation of
$C,$
\begin{equation}
CBC=A\label{eq:C-scale}
\end{equation}
Multiplying the equation on both sides by $B^{1/2}$, we get
\[
B^{1/2}\left(  CBC\right)  B^{1/2}=B^{1/2}AB^{1/2}
\]
Writing the $B$ in the middle as the factor $B^{1/2}B^{1/2}$ then yields
\[
(B^{1/2}CB^{1/2})^{2}=B^{1/2}AB^{1/2}.
\]
Positive definite matrix has unique square root. The calculation does not
require $A$ and $B$ to commute. Hence the unique positive definite solution
$C$ is determined by
\begin{equation}
B^{1/2}CB^{1/2}=(B^{1/2}AB^{1/2})^{1/2}.\label{eq:C}
\end{equation}
For $H=A$ or $B,$ substituting of $z=H^{-1/2}x$ in $\left(
\ref{eq:student-aH}\right)  $ yields
\[
a_{p}(H)=\left(  \int_{\mathbb{R}^{d}}\left(  1+h_{I}\left(  x\right)
\right)  ^{-p}(\det H)^{-1/2}dx\right)  ^{2/(2p-d)}=a_{p}(I)(\det
H)^{-1/(2p-d)}.
\]
Since $\det A=(\det C)^{2}\det B$ by taking determinants in $CBC=A$, we have
\[
\frac{a_{p}(B)}{a_{p}(A)}=(\det C)^{2/(2p-d)}.
\]
Inverting $CBC=A$ and multiplying on both sides by $C$, we have
$C\operatorname{inv}(A)C=\operatorname{inv}(B)$. For $H=A$ or $B,$, let
$\Sigma_{H}$ be the scale matrix of $\left(  \ref{eq:studentparameters}
\right)  $ with $k=2p-d$. Choosing
\begin{equation}
M=\rho C\text{ with }\rho=(\det C)^{1/(2p-d)}\label{eq:M}
\end{equation}
we therefore have
\[
M\Sigma_{A}M=\frac{2\rho^{2}a_{p}(A)}{k}C\operatorname{inv}(A)C=\frac
{2a_{p}(B)}{k}\operatorname{inv}(B)=\Sigma_{B}.
\]
Section~\ref{section:powers} shows that the matrix $M$ matching the two
Student scales controls the gradient of the transport map throughout the
following classes.

\begin{theorem}
\label{theorem:matrix}Let $d\geqslant1$, $2p>d$, $A,B$ be positive definite
$d$ by $d$ matrices and $(\mu,\nu)\in\mathcal{C}_{p}(A,B)$ as in $\left(
\ref{eq:laws}\right)  \left(  \ref{eq:potentials}\right)  $ with target root
$Q=f_{\nu}^{-1/p}$ on the open convex domain $\Omega$. Suppose that
$p\geqslant d-1$, or that $Q$ on $\Omega$ is a supremum of a nonempty family
of quadratic functions $y\mapsto a+h_{B}\left(  y-z\right)  $ indexed by
$a\geqslant0$ and $z\in\mathbb{R}^{d}$. Then the monotone transport map
between $\mu,\nu$ has a representative $T=\nabla\varphi$, where $\varphi$ is
convex and belongs to $C^{1}\left(  \mathbb{R}^{d}\right)  $. For $M$ given by
$\left(  \ref{eq:C}\right)  \left(  \ref{eq:M}\right)  $, the function
$x\mapsto x^{\mathsf{T}}Mx/2-\varphi(x)$ is convex. In particular, the map $T$
is Lipschitz with
\[
\operatorname{Lip}\left(  T\right)  \leqslant\lambda_{\max}\left(  M\right)
\]
and
\begin{equation}
0\leqslant DT(x)\leqslant M\text{ for Lebesgue-almost every }x.
\label{eq:derivative}
\end{equation}
For every $A,B>0$ and $2p>d$, the pair $(\tau_{p,A},\tau_{p,B})$ of $\left(
\ref{eq:minimum}\right)  $ satisfies $T(x)=Mx$ for all $x\in\mathbb{R}^{d}$.
\end{theorem}

If $A=\rho B$ with $\rho>0$, then the solution to $\left(  \ref{eq:C-scale}
\right)  $ is $C=\sqrt{\rho}I$ and $\det C=\rho^{d/2}$. The exponent of $\rho$
in $M$ of $\left(  \ref{eq:M}\right)  $ is $1/2+d/(2(2p-d))=p/(2p-d)$. Under
the assumptions of Theorem~\ref{theorem:matrix}, the map is a contraction if
$A=B$, i.e. $\rho=1$, and $p=d$ yields the sharp constant $\rho$. In
particular, for $A=\alpha I$ and $B=\beta I$ with $\alpha,\beta>0$, the best
Lipschitz bound is
\begin{equation}
\left(  \frac{\alpha}{\beta}\right)  ^{p/(2p-d)}.\label{eq:isotropic}
\end{equation}

\subsection{The range of powers for a uniform Lipschitz bound}

Carlier, Figalli and Santambrogio \cite[Theorems~1.1, 1.2 and~3.2]
{carlier2024optimal} considers negative powers with $p=q=d$\ and impose
weighted bounds on the roots and their derivatives. For $d\leqslant p\leqslant
q$, Ammari and Figalli \cite[Remark~1.1 and Theorem~1.2]{ammari2026dimension}
obtain bounds uniform in the powers and dimension under growth and gradient
assumptions. They identify the obstruction from tails for $d\leqslant q<p$.
For a different Monge-Amp\`{e}re equation in which the source potential is the
transport potential, see \cite{khanh2024variant}.

\begin{theorem}
\label{theorem:mixed}Let $d\geqslant1$, $2p>d$, $q>0$, and $A,B$ be positive
definite $d$ by $d$ matrices. For the class defined by $\left(  \ref{eq:laws}
\right)  \left(  \ref{eq:potentials}\right)  $, a finite uniform bound on the
Lipschitz constants of the monotone transport map in $\mathcal{C}_{p,q}(A,B)$
exists if
\begin{equation}
p\leqslant q,\qquad q\geqslant d-1. \label{eq:range}
\end{equation}

\end{theorem}

For $d\leqslant2$ we have $p>d/2\geqslant d-1$, so $p\leqslant q$ suffices.

\section{A quick taste of Theorem \ref{theorem:ratio}}

\label{section:logcomparison}

To get a quick taste of Theorem \ref{theorem:ratio}, we apply it log-cocnave
perturnations of an arbitrary nondegenerate Gaussian. Let $d\geqslant1$,
$a\in\mathbb{R}^{d}$ and let $H$ be a positive definite $d$ by $d$ matrix. Let
$\gamma$ be the Gaussian of mean $a$ and covariance $\operatorname{inv}(H)$.
Let $v:\mathbb{R}^{d}\mapsto\mathbb{R}$ be convex and let $w:\mathbb{R}
^{d}\mapsto\mathbb{R}\cup\{+\infty\}$ be proper convex. Suppose that
\begin{equation}
d\mu=e^{v}d\gamma,\qquad d\nu=e^{-w}d\gamma\label{eq:log-perturbation}
\end{equation}
are probability measures, with $e^{-\infty}=0$. When $\gamma$ is the standard
Gaussian distribution, these correspond to the original setting of
Caffarelli's contraction theorem
\cite{caffarelli2000monotonicity,fathi2020proof,gozlan2026presenting}. To
apply the theorem, let $f_{\mu},f_{\nu}$ be the densities of $\mu,\nu$ (w.r.t.
$dx$)$,$ let $\Omega$ be the interior of $\left\{  w<\infty\right\}  $ and set
$f_{\nu}=0$ outside $\Omega$. For $u\in\mathbb{R}^{d}$ and $x\in u+\Omega$, the
ratio in $\left(  \ref{eq:region}\right)  $ satisfies
\begin{align}
\log R_{u}(x) &  =v(x)+w(x-u)+h_{H}(x-u-a)-h_{H}(x-a)\label{eq:gaussianratio}
\\
&  =v(x)+w(x-u)-(x-a)^{\mathsf{T}}Hu+h_{H}(u).\nonumber
\end{align}
It is convex in $x.$ Hence $D_{u}=\left\{  x\in u+\Omega:\log R_{u}\left(
x\right)  <0\right\}  $ is convex. For $d\geqslant2$ the function
\[
R_{u}(x)^{1/\left(  d-1\right)  }=\exp\left[  (\log R_{u})/(d-1)\right]
\]
is convex by composition with increasing convex function. Its values on
$D_{u}$ lie in $\left(  0,1\right)  $, so its composition with the increasing
convex function
\[
t\mapsto\frac{1}{1-t}
\]
yields precisely the required convexity of $\left(  \ref{eq:test}\right)  $.
Thus Theorem~\ref{theorem:ratio} yields the contracting monotone transport map
between the log-concave perturbations $\left(  \ref{eq:log-perturbation}
\right)  .$ By convexity, $\nu$ is dominated by a translated Gaussian, hence
has finite second moment. If $\mu$ also has a finite second moment, then the
monotone transport map between them is the Brenier optimal map.

It is the convexity of $\log R_{u}$ in $\left(  \ref{eq:gaussianratio}\right)
$ that ensures the convexity of $R_{u}(x)^{1/\left(  d-1\right)  }$ which in
turns yields the required convexity of Theorem \ref{theorem:ratio}. This shows
a clear distinction between Caffarelli's setting and that in
Section~\ref{section:sharpresults}. As we will see in
Section~\ref{section:powers}, $\left(  \ref{eq:test}\right)  $ can hold even
when $R_{u}^{1/(d-1)}$ fails to be convex.

A contraction yields a Hessian matrix bound as implied by the lemma below,
this will also be used in Section~\ref{section:matrixcomparison}.

\begin{lemma}
\label{lem:contraction-matrix}For any convex $g\in C^{1}(\mathbb{R}^{d})$ with
$1$-Lipschitz gradient $T=\nabla g$, the function $h_{I}-g$ is convex.
\end{lemma}

\begin{proof}
Indeed, by Cauchy-Schwarz inequality and the Lipschitz property of $T$, for
$x,y\in\mathbb{R}^{d}$,
\[
\left(  T\left(  x\right)  -T\left(  y\right)  \right)  \cdot\left(
x-y\right)  \leqslant\left\vert T(x)-T(y)\right\vert \left\vert x-y\right\vert
\leqslant\left\vert x-y\right\vert ^{2}.
\]
For any $x,e\in\mathbb{R}^{d}$, this makes the derivative $t\mapsto
(x+te-T(x+te))\cdot e$ of $t\mapsto(h_{I}-g)(x+te)$ nondecreasing. Thus
$h_{I}-g$ is convex on every line.
\end{proof}

\section{A determinant inequality on contact sets}

\label{section:second}

For a $C^{1}$ convex function $g,$ write
\begin{equation}
T_{g}(z)=z-\nabla g(z),\qquad B_{g}(z)=I-D^{2}g(z).\label{eq:Tg}
\end{equation}
We use $B_{g}(z)$ only where $\nabla g$ is differentiable. There $D^{2}g$ is
symmetric by twice differentiability, positive semidefinite by convexity and
bounded above by $I$ because $\operatorname{Lip}(\nabla g)\leqslant1$. Thus
$0\leqslant B_{g}\leqslant I$ and $0\leqslant\det B_{g}\leqslant1$. To
facilitate proof, we define the increasing function
\begin{equation}
\Phi_{k}\left(  t\right)  =\frac{1}{1-t^{1/k}},\text{ }\forall t\in\left[
0,1\right)  ,\qquad\Phi_{k}\left(  1\right)  =\infty.\label{eq:Phi}
\end{equation}

The following lemma expresses membership in a common contact set by equality
in Jensen's inequality. Its formulation allows singular measure supported on
the set.

\begin{lemma}
\label{lemma:jacobian}Let $d\geqslant1$ and let $g\in C^{1}\left(
\mathbb{R}^{d}\right)  $ be convex with $1$-Lipschitz gradient. Let $Z$ be a
square integrable random vector in $\mathbb{R}^{d}$ whose distribution is not a point
mass. Write $x=\mathbb{E}Z$ and assume
\begin{equation}
\mathbb{E}g(Z)=g(x). \label{eq:Jansen-equality}
\end{equation}
Suppose that $\nabla g$ is differentiable at $x$ and almost surely at $Z$.
With $B_{g}$ defined in $\left(  \ref{eq:Tg}\right)  $ and $\Phi_{k}$ given by
$\left(  \ref{eq:Phi}\right)  $, in dimension $d\geqslant2$ we have
\begin{equation}
\mathbb{E}\Phi_{d-1}\left(  \det B_{g}\left(  Z\right)  \right)  \leqslant
\Phi_{d-1}\left(  \det B_{g}\left(  x\right)  \right)  . \label{eq:Jacobian}
\end{equation}
In dimension one the same assumptions imply $B_{g}(x)=1$.
\end{lemma}

\subsection{A concave mean of inverse eigenvalues}

For $d\geqslant2$, fix $k=d-1$ and a point $z$ where $\nabla g$ is
differentiable. To see which scalar comparison will give $\left(
\ref{eq:Jacobian}\right)  $, suppose that $B_{g}(z)$ fixes a unit vector and
that its eigenvalues $b_{1},\ldots,b_{k}$ on the orthogonal complement are all
less than one. The inverse of the restricted Hessian of $g$ has eigenvalues
$c_{i}=1/(1-b_{i})$. When these eigenvalues are equal, $\Phi_{k}(\det
B_{g}(z))$ recovers their common value, since $\Phi_{k}(b^{k})=1/(1-b)$. For
general eigenvalues we need the corresponding mean to be concave.

\begin{lemma}
\label{lemma:concavity}For every integer $k\geqslant1$, the function
\begin{equation}
F\left(  c_{1},\ldots,c_{k}\right)  =\Phi_{k}\left(  \prod_{i=1}^{k}\left(
1-\frac{1}{c_{i}}\right)  \right)  \label{eq:scalar}
\end{equation}
is concave on $\left[  1,\infty\right)  ^{k}$, where $\Phi_{k}$ is defined in
$\left(  \ref{eq:Phi}\right)  $. It is also nondecreasing in each coordinate.
\end{lemma}

\begin{proof}
We reduce concavity to a one-variable test by expressing $F$ as a mean. We
check monotonicity directly, since later we must also compare two different
inputs to $F$.

\textbf{1}. Since each $1-1/c_{i}$ is nonnegative and increasing on $\left[
1,\infty\right)  $, the product in $\left(  \ref{eq:scalar}\right)  $ is
nondecreasing in each $c_{i}$. The same holds for $F$ by $\left(
\ref{eq:Phi}\right)  $.

\textbf{2}. On $(1,\infty)^{k}$, $F$ is a quasi-arithmetic mean \cite[Section
2.1]{pales2018best}. Indeed, $1-1/c_{i}$ belongs to $\left(  0,1\right)  .$
Substituting $\left(  \ref{eq:Phi}\right)  $ into $\left(  \ref{eq:scalar}
\right)  $ yields
\[
\frac{1}{F\left(  c_{1},\ldots,c_{k}\right)  }=1-\left(  \prod_{i=1}
^{k}\left(  1-\frac{1}{c_{i}}\right)  \right)  ^{1/k}.
\]
Thus $F\left(  c_{1},\ldots,c_{k}\right)  >1.$So the increasing function
$f\left(  t\right)  =\log\left(  1-1/t\right)  $ for $t>1$ satisfies
\[
f(F(c_{1},\ldots,c_{k}))=\frac{1}{k}\sum_{i=1}^{k}f(c_{i}).
\]
To apply the concavity criterion of \cite[Theorem~2.2]{pales2018best},
differentiate $f$ on $(1,\infty)$. We obtain
\[
f^{\prime}\left(  t\right)  =\frac{1}{t\left(  t-1\right)  },\qquad
f^{\prime\prime}\left(  t\right)  =-\frac{2t-1}{t^{2}\left(  t-1\right)  ^{2}
},\qquad\frac{f^{\prime}\left(  t\right)  }{f^{\prime\prime}\left(  t\right)
}=-\frac{2t-1}{4}+\frac{1}{4\left(  2t-1\right)  }.
\]
Both $f^{\prime}$ and $f^{\prime\prime}$ are nonzero. The quotient $f^{\prime
}/f^{\prime\prime}$ is negative, and differentiating $f^{\prime}
/f^{\prime\prime}$ twice, we get
\[
\left(  \frac{f^{\prime}}{f^{\prime\prime}}\right)  ^{\prime}\left(  t\right)
=-\frac{1}{2}-\frac{1}{2(2t-1)^{2}},\qquad\left(  \frac{f^{\prime}}
{f^{\prime\prime}}\right)  ^{\prime\prime}\left(  t\right)  =\frac
{2}{(2t-1)^{3}}>0.
\]
Since $f$ is twice continuously differentiable and $f^{\prime}/f^{\prime
\prime}$ is negative and convex, we can apply \cite[Theorem~2.2]
{pales2018best} to get the midpoint concavity of $F$. Thus the continuity of
$F$ and the dyadic approximation yields the desired concavity of $F$ on
$(1,\infty)^{k}.$ Finally, to extend the convexity to the boundary, let
$0\leqslant\theta\leqslant1,$ $\varepsilon>0$ and $\mathbf{1\in}\mathbb{R}
^{k}$ be the vector of all ones. By the concavity on $(1,\infty)^{k},$ for
$x,y\in\left[  1,\infty\right)  ^{k},$
\[
F\left(  \left(  1-\theta\right)  x+\theta y+\varepsilon\mathbf{1}\right)
\geqslant\left(  1-\theta\right)  F\left(  x+\varepsilon\mathbf{1}\right)
+\theta F\left(  y+\varepsilon\mathbf{1}\right)  .
\]
Since $F$ is continuous at each finite boundary point, letting $\varepsilon
\rightarrow0$ proves the concavity on $[1,\infty)^{k}$.
\end{proof}

\subsection{Second variation on a contact set}

We first record an integrability estimate used both here and in
Section~\ref{section:cancellation}. For every $g\in C^{1}(\mathbb{R}^{d})$
with $1$-Lipschitz gradient, integrating on the segment from $0$ to $z$, we have

\begin{equation}
\left\vert g\left(  z\right)  \right\vert \leqslant\left\vert g\left(
0\right)  \right\vert +\int_{0}^{1}\left\vert \nabla g\left(  tz\right)
\right\vert \left\vert z\right\vert dt\leqslant\left\vert g\left(  0\right)
\right\vert +|\nabla g(0)|\left\vert z\right\vert +\frac{\left\vert
z\right\vert ^{2}}{2},\text{ }z\in\mathbb{R}^{d}. \label{eq:growthdual}
\end{equation}
In the second line we used $\left\vert \nabla g(tz)-\nabla g(0)\right\vert
\leqslant t\left\vert z\right\vert $.

\begin{proof}
[Proof of Lemma~\ref{lemma:jacobian}]Let $g\in C^{1},Z,x$ satisfy the
assumptions of Lemma~\ref{lemma:jacobian} and let $B_{g}=I-D^{2}g$ wherever
$\nabla g$ is differentiable. First we find one direction in which $B_{g}$
acts as the identity throughout the contact set wherever the derivative
exists. In the orthogonal complement we use a second variation of Jensen's
inequality to compare inverse Hessians. We then apply
Lemma~\ref{lemma:concavity} in a basis chosen at the barycenter.

\textbf{1}. Finding a fixed unit direction. We show that the support of $Z$
lies in the contact set of the plane supporting $g$ at $x$. By $\left(
\ref{eq:growthdual}\right)  $ and square integrability of $Z$, $g(Z)$ is
integrable. Since $x=\mathbb{E}Z$ and $\mathbb{E}g(Z)=g(x)$, the nonnegative
variable $g(Z)-g(x)-\nabla g(x)\cdot(Z-x)$ has zero expectation. It must
therefore vanish almost surely. Its zero set as a function of $Z$ is the
contact set
\[
C_{g}=\left\{  z:g\left(  z\right)  =g\left(  x\right)  +\nabla g\left(
x\right)  \cdot\left(  z-x\right)  \right\}  .
\]
This set is convex and closed by continuity. It also contains $x$ and the
support of $Z$. Since $\nabla g(x)$ is subdifferential, for every
$y\in\mathbb{R}^{d}$ and every $z\in C_{g},$
\[
g\left(  y\right)  \geqslant g\left(  x\right)  +\nabla g(x)\cdot\left(
y-x\right)  =g\left(  z\right)  +\nabla g(x)\cdot\left(  y-z\right)  .
\]
Thus $\nabla g(x)\in\partial g\left(  z\right)  =\left\{  \nabla g\left(
z\right)  \right\}  .$ The last equality uses the differentiability of $g.$
The gradient of $g$ is therefore constant on the contact set. Since the distribution of
$Z$ is not a point mass, we can choose distinct points $z_{1},z_{2}$ from the
support of $Z$ and let
\[
e=\frac{z_{1}-z_{2}}{\left\vert z_{1}-z_{2}\right\vert }.
\]
At any point $w\in C_{g}$ where $\nabla g$ is differentiable, the whole
segment from $w$ to $z_{i}$ lies in $C_{g}$. For $i=1,2$ we therefore have
\[
D^{2}g\left(  w\right)  \left(  z_{i}-w\right)  =\lim_{t\rightarrow0}
\frac{\nabla g\left(  w+t\left(  z_{i}-w\right)  \right)  -\nabla g\left(
w\right)  }{t}=0.
\]
Subtracting the two equalities and dividing by $\left\vert z_{1}
-z_{2}\right\vert >0$ shows that $D^{2}g\left(  w\right)  e=0$. Note that we
only need one-sided derivatives along the two segments, even when $w$ is on
the boundary of the contact set. If $d=1,$ this forces $D^{2}g(w)=0$ and
$B_{g}(w)=1$. For $d\geqslant2,$ let $k=d-1\geqslant1$, at any point $w\in
C_{g}$ where $\nabla g$ is differentiable, the orthogonal complement
$e^{\perp}$ is invariant under $D^{2}g(w).$ Indeed, by symmetry and that
$D^{2}g(w)e=0,$ we have
\[
e\cdot D^{2}g(w)v=D^{2}g(w)e\cdot v=0\text{ for every }v\in e^{\perp}.
\]
Let $H(w)$ denote the restriction of $D^{2}g\left(  w\right)  $ to $e^{\perp}
$.
\[
H\left(  w\right)  =\left.  D^{2}g\left(  w\right)  \right\vert _{e^{\perp}}.
\]
Fix an orthonormal eigenbasis $e_{1},...,e_{k}$ of $H(x)$ in $e^{\perp}.$ We
use this same basis for every $w$. In the decomposition $\mathbb{R}e\oplus
e^{\perp}$,
\[
D^{2}g\left(  w\right)  =\left(
\begin{array}
[c]{cc}
0 & 0\\
0 & H\left(  w\right)
\end{array}
\right)  ,\qquad B_{g}(w)=\left(
\begin{array}
[c]{cc}
1 & 0\\
0 & I-H\left(  w\right)
\end{array}
\right)  .
\]
Restricting $D^{2}g\left(  w\right)  $ to $e^{\perp}$ and taking determinant
of $B_{g}(w)$ yield
\begin{equation}
0\leqslant H\left(  w\right)  \leqslant I,\qquad\det B_{g}\left(  w\right)
=\det\left(  I-H\left(  w\right)  \right)  . \label{eq:restriction}
\end{equation}
This holds for $w=x$ and almost surely all $w=$ $Z$. Since $g\in C^{1},$ the
composition $H\left(  Z\right)  $ is measurable, and by $\left(
\ref{eq:restriction}\right)  $ we may choose a measurable version of it so
that $\left\Vert H\left(  Z\right)  \right\Vert \leqslant1.$ In particular,
every entry of $H\left(  Z\right)  $ is bounded, since $\left\vert \left[
H\left(  Z\right)  \right]  _{ij}\right\vert \leqslant\left\Vert H\left(
Z\right)  \right\Vert ,$ $\forall i,j.$

\textbf{2}. The second variation of Jensen's inequality. Our first goal is
$\left(  \ref{eq:variable}\right)  $, which bounds the quadratic form of
$H(x)$ on the mean perturbation by the expected quadratic form of $H(Z)$. Let
$V$ be any bounded random vector in $e^{\perp}$ on the same probability space
as $Z$. For each $t\in\mathbb{R}$, both $Z+tV$ and $Z-tV$ are square
integrable by assumption. Equation~$\left(  \ref{eq:growthdual}\right)  $
ensures integrability of their images under $g$. Apply Jensen's inequality to
$Z+tV$ and $Z-tV$,
\[
g\left(  x\pm t\mathbb{E}V\right)  =g\left(  \mathbb{E}\left(  Z\pm tV\right)
\right)  \leqslant\mathbb{E}\left(  g\left(  Z\pm tV\right)  \right)  .
\]
Adding the two inequalities and subtracting $2g(x)=2\mathbb{E}g(Z)$ yields
\begin{equation}
\Delta_{t}\left(  x,\mathbb{E}V\right)  \leqslant\mathbb{E}\Delta_{t}\left(
Z,V\right)  ,\label{eq:difference-bound}
\end{equation}
where $\Delta_{t}\left(  z,v\right)  $ is the second-order central difference
quotient
\[
\Delta_{t}\left(  z,v\right)  =\frac{g\left(  z+tv\right)  +g\left(
z-tv\right)  -2g\left(  z\right)  }{t^{2}}.
\]
To pass to second derivatives under the expectation, we first look for a bound
of $\Delta_{t}\left(  Z,V\right)  $. For any $z,h,$
\[
0\leqslant g(z+h)-g(z)-\nabla g(z)\cdot h=\int_{0}^{1}\left(  \nabla g\left(
z+rh\right)  -\nabla g\left(  z\right)  \right)  \cdot h\,dr\leqslant
\frac{\left\vert h\right\vert ^{2}}{2}.
\]
Adding this estimate for $h=tV$ and $h=-tV$ yields the bound $\Delta
_{t}\left(  Z,V\right)  \leqslant\left\vert V\right\vert ^{2}.$ Recall that we
have assumed $\nabla g$ is differentiable at $x$ and almost surely at $Z$.
Send $t\rightarrow0$ in $\left(  \ref{eq:difference-bound}\right)  ,$ the
dominated therefore yields
\begin{equation}
(\mathbb{E}V)^{\mathsf{T}}H(x)(\mathbb{E}V)\leqslant\mathbb{E}[V^{\mathsf{T}
}H(Z)V].\label{eq:variable}
\end{equation}

\textbf{3}. Bounds of the inverse Hessian. Since $H\left(  w\right)  $ might
be singular, we consider a perturbation of it. Fix $\delta>0$ and let
\[
H_{\delta}(w)=H(w)+\delta I.
\]
By $\left(  \ref{eq:restriction}\right)  ,$ for $w=x$ and almost surely all
$w=Z$, every eigenvalue of $H_{\delta}(w)$ lies in $\left[  δ ,1+δ
\right]  $. Hence
\begin{equation}
\frac{1}{1+\delta}I\leqslant\operatorname{inv}\left(  H_{\delta}(w)\right)
\leqslant\frac{1}{\delta}I.\label{eq:inverse-H}
\end{equation}
Let $V$ be any bounded random vector in $e^{\perp}.$ Adding $\delta\left(
\mathbb{E}V\right)  ^{2}\leqslant\delta\mathbb{E}V^{2}$ to $\left(
\ref{eq:variable}\right)  $ yields
\begin{equation}
(\mathbb{E}V)^{\mathsf{T}}H_{\delta}(x)(\mathbb{E}V)\leqslant\mathbb{E}
[V^{\mathsf{T}}H_{\delta}(Z)V].\label{eq:Hession-bound}
\end{equation}
Fix any $v\in e^{\perp}$ and set $V=\operatorname{inv}\left(  H_{\delta
}(Z)\right)  v.$ For any positive definite matrix $K$, completing the square
about the quadratic function of $u$ yields
\begin{equation}
2v\cdot u-u^{\mathsf{T}}Ku=v^{\mathsf{T}}\operatorname{inv}\left(  K\right)
v-\left(  u-\operatorname{inv}\left(  K\right)  v\right)  ^{\mathsf{T}
}K\left(  u-\operatorname{inv}\left(  K\right)  v\right)
.\label{eq:opt-quadratic}
\end{equation}
The maximum over $u\in\mathbb{R}^{d}$ is therefore $v^{\mathsf{T}
}\operatorname{inv}(K)v$, attained at $u=\operatorname{inv}(K)v$. Applying the
bound to $K=H_{\delta}(x)$ and $u=\mathbb{E}V$ yields
\[
2v\cdot\mathbb{E}V-\left(  \mathbb{E}V\right)  ^{\mathsf{T}}H_{\delta
}(x)\mathbb{E}V\leqslant v^{\mathsf{T}}\operatorname{inv}\left(  H_{\delta
}(x)\right)  v.
\]
By the definition of $V$,
\[
V^{\mathsf{T}}H_{\delta}(Z)V=v\cdot V=v^{\mathsf{T}}\operatorname{inv}\left(
H_{\delta}(Z)\right)  v.
\]
Since inversion is continuous on the positive definite matrices, the choice of
$V$ is measurable, and bounded since
\[
\left\vert V\right\vert =\left\Vert \operatorname{inv}\left(  H_{\delta
}(Z)\right)  \right\Vert \left\vert v\right\vert \leqslant\left\vert
v\right\vert /\delta
\]
by $\left(  \ref{eq:inverse-H}\right)  $. Hence $\left(
\ref{eq:Hession-bound}\right)  $ is applicable to this $V.$ Taking
expectation, substituting it into the proceeding inequality and using $\left(
\ref{eq:Hession-bound}\right)  ,$ we therefore obtain
\begin{align*}
\mathbb{E}\left[  v^{\mathsf{T}}\operatorname{inv}\left(  H_{\delta
}(Z)\right)  v\right]   &  =2v\cdot\mathbb{E}V-\mathbb{E}[V^{\mathsf{T}
}H_{\delta}(Z)V]\\
&  \leqslant2v\cdot\mathbb{E}V-\left(  \mathbb{E}V\right)  ^{\mathsf{T}
}H_{\delta}(x)\mathbb{E}V\leqslant v^{\mathsf{T}}\operatorname{inv}\left(
H_{\delta}(x)\right)  v.
\end{align*}
This holds for all $v\in e^{\perp},$ so
\begin{equation}
\mathbb{E}\left[  \operatorname{inv}\left(  H_{\delta}(Z)\right)  \right]
\leqslant\operatorname{inv}\left(  H_{\delta}(x)\right)
\label{eq:inverse-concave}
\end{equation}
in the order of quadratic forms of the space $e^{\perp}.$ To apply Lemma
\ref{lemma:concavity}, we still need to ensure $\operatorname{inv}\left(
H_{\delta}(Z)\right)  $ has all eigenvalues at least one. So we let
\[
K_{\delta}(w)=\left(  1+\delta\right)  \operatorname{inv}\left(  H_{\delta
}(w)\right)  .
\]
Hence $\left(  \ref{eq:inverse-H}\right)  $ in combination with $\left(
\ref{eq:inverse-concave}\right)  $ yields
\begin{equation}
I\leqslant K_{\delta}(w)\leqslant\frac{1+\delta}{\delta}I,\qquad
\mathbb{E}K_{\delta}(Z)\leqslant K_{\delta}(x).\label{eq:inverse}
\end{equation}

\textbf{4}. It remains to deduce $\left(  \ref{eq:Jacobian}\right)  $ from
$\left(  \ref{eq:inverse}\right)  $. First, by the definition of $K_{\delta}
$,
\[
I-\operatorname{inv}(K_{\delta}(w))=I-\frac{H(w)+\delta I}{1+\delta}
=\frac{I-H(w)}{1+\delta}.
\]
Under the orthonormal eigenbasis $e_{1},\ldots,e_{k}$ fixed earlier, its
eigenvalues are nonnegative by $\left(  \ref{eq:restriction}\right)  $. Both
$H_{\delta}(x),$ $K_{\delta}(x)$ are diagonal under this basis. But the random
matrix $K_{\delta}(Z)$ need not be diagonal in this basis. For $w=x$ and
almost surely all $w=Z$, let $c_{i}(w)$ be the diagonal entries of $K_{\delta
}(w),$
\[
c_{i}(w)=e_{i}^{\mathsf{T}}K_{\delta}(w)e_{i},\text{ }i=1,...,k.
\]
By $\left(  \ref{eq:inverse}\right)  $,
\[
1\leqslant c_{i}(w)\leqslant\frac{1+\delta}{\delta}.
\]
Applying Cauchy-Schwarz inequality to $K_{\delta}^{1/2}\left(  w\right)
e_{i}$ and $\operatorname{inv}(K_{\delta}^{1/2}\left(  w\right)  )e_{i}$, we
have
\[
1\leqslant c_{i}(w)(\operatorname{inv}(K_{\delta}\left(  w\right)  ))_{ii},
\]
because the inner product of the two vectors is $1.$ In particular
\[
0\leqslant\left[  I-\operatorname{inv}(K_{\delta}(w))\right]  _{ii}
\leqslant1-\frac{1}{c_{i}(w)}\leqslant\frac{1}{1+\delta}<1.
\]
By Hadamard's determinant inequality \cite[Theorem~7.8.1]{horn2012matrix}
applied to the positive semidefinite matrix $I-\operatorname{inv}(K_{\delta
}(w))$, we have
\begin{equation}
\frac{\det B_{g}(w)}{(1+\delta)^{k}}=\det(I-\operatorname{inv}(K_{\delta
}(w)))\leqslant\prod_{i=1}^{k}\left(  1-\frac{1}{c_{i}(w)}\right)
.\label{eq:diagonal}
\end{equation}
The first equality in $\left(  \ref{eq:diagonal}\right)  $ follows from
$\left(  \ref{eq:restriction}\right)  $. At $w=x$ the matrix $K_{\delta}(x)$
is diagonal in the chosen eigenbasis, so the evalution of $\left(
\ref{eq:diagonal}\right)  $ at $w=x$ yields the equality
\begin{equation}
\frac{\det B_{g}(x)}{(1+\delta)^{k}}=\det(I-\operatorname{inv}(K_{\delta
}(x)))=\prod_{i=1}^{k}\left(  1-\frac{1}{c_{i}(x)}\right)
.\label{eq:evaluation-x}
\end{equation}
Let $F$ be the function in $\left(  \ref{eq:scalar}\right)  $ and form the
vector $c(w)=(c_{1}(w),\ldots,c_{k}(w))$ of diagonal entries. By
Lemma~\ref{lemma:concavity} with $k=d-1$, $F$ is concave and nondecreasing in
each coordinate. The diagonal part of $\left(  \ref{eq:inverse}\right)  $
satisfies $\mathbb{E}c_{i}(Z)\leqslant c_{i}(x)$ for every $i$. Hence Jensen's
inequality implies
\[
\mathbb{E}F(c(Z))\leqslant F(\mathbb{E}c(Z))\leqslant F(c(x)).
\]
Applying the increasing function $\Phi_{k}$ in $\left(  \ref{eq:diagonal}
\right)  $ and using $\left(  \ref{eq:evaluation-x}\right)  $, we obtain
\[
\mathbb{E}\Phi_{k}\left(  \frac{\det B_{g}(Z)}{(1+\delta)^{k}}\right)
\leqslant\mathbb{E}F(c(Z))\leqslant F(c(x))=\Phi_{k}\left(  \frac{\det
B_{g}(x)}{(1+\delta)^{k}}\right)  .
\]
For fixed $\delta>0$ both arguments of $\Phi_{k}$ are below one. As $\delta$
decreases to $0,$ they increase to the unscaled determinants. So the monotone
convergence theorem proves $\left(  \ref{eq:Jacobian}\right)  $.
\end{proof}

\section{Proof via forward projection in the convex order}

\label{section:test}

We now prove Theorem~\ref{theorem:ratio}. For probabilities of finite second
moment, the theory of Wasserstein projection in the convex orderthe provides
us with a route to contraction. When the finite second moment condition is
absent, we use localization and a common change of power to reduce it to the
finite second moment case.

\subsection{The forward projection and its density}

\label{section:projection}

We now briefly review Wasserstein forward projection in the convex order, we
refer to \cite{alfonsi2020sampling,gozlan2020mixture,kim2024backward} for more
details. Let $\mathcal{P}_{2}\left(  \mathbb{R}^{d}\right)  $ consist of the
probability distributions of finite second moment.

For $\mu,\nu\in\mathcal{P}_{2}\left(  \mathbb{R}^{d}\right)  $, $\mu$ is
dominated in the convex order by $\nu,$ written $\mu\leqslant_{c}\nu,$ if
\[
\int hd\alpha\leqslant\int hd\beta\text{ for every finite convex }h\text{ on
}\mathbb{R}^{d}.
\]
By Strassen's theorem \cite{strassen1965existence}, this is equivalent to the
existence of $X\sim\alpha$, $Z\sim\beta$ with $\mathbb{E}\left[  Z\mid
X\right]  =X$. The Wasserstein forward projection seeks to minimize $W_{2}
^{2}\left(  \eta,\nu\right)  $ over $\eta\in\mathcal{P}_{2}\left(
\mathbb{R}^{d}\right)  $ with $\mu\leqslant_{c}\eta.$ Here $W_{2}\left(
\eta,\nu\right)  $ is the Wasserstein distance with cost $\left\vert
x-y\right\vert ^{2}.$ The forward projection, i.e., the minimizer exists and
is unique if $\nu$ is absolutely continuous. Denote the forward projection of
$\nu$ by $\bar{\nu}.$ As with the classical optimal transport, the forward
projection has the duality
\begin{equation}
W_{2}^{2}\left(  \bar{\nu},\nu\right)  =\min_{\eta\in\mathcal{P}
_{2}(\mathbb{R}^{d}),\,\mu\leqslant_{c}\eta}W_{2}^{2}\left(  \eta,\nu\right)
=\max_{g\text{ convex}}\left[  \int g\left(  x\right)  d\mu-\int Q_{\bar{2}
}\left(  g\right)  \left(  y\right)  d\nu\right]  ,\label{eq:projection}
\end{equation}
where
\[
Q_{\bar{2}}\left(  g\right)  \left(  y\right)  =\sup_{x\in\mathbb{R}^{d}
}\left[  g\left(  x\right)  -\left\vert x-y\right\vert ^{2}\right]  .
\]
By \cite[Theorem 6.2]{kim2024backward}, the dual $\left(  \ref{eq:projection}
\right)  $ is attained at some continuous convex function $\varphi$ of at most
quadratic growth. The optimal potential $\varphi$ satisfies the contact
condition \cite[Theorem 4.11]{kim2024backward},
\begin{equation}
\int\varphi d\mu=\int\varphi d\bar{\nu}.\label{eq:contact}
\end{equation}
See also \cite{gozlan2025quadratic}. If $\mu$ has full support on
$\mathbb{R}^{d},$ the optimal dual potential $\varphi$ indeed belongs to
$C^{1}\left(  \mathbb{R}^{d}\right)  $ and has $D^{2}\varphi\leqslant I$. This
is proved in \cite{gozlan2026presenting} via regularity of Moreau envelope. To
see a direct proof, write
\[
\bar{\varphi}_{0}\left(  x\right)  =\frac{1}{2}\left\vert x\right\vert
^{2}-\frac{1}{2}\varphi\left(  x\right)  .
\]
By \cite[Theorem 7.6]{kim2024backward},
\[
\frac{1}{2}\bar{\varphi}_{0}^{\ast}\left(  y\right)  -\frac{1}{2}\left\vert
y\right\vert ^{2}\text{ is convex.}
\]
The convexity is equivalent to $\bar{\varphi}_{0}$ being convex \cite[Lemma
A.2 (i)]{kim2024backward}. Since $\varphi\in L^{1}\left(  d\mu\right)  $, thus
$\bar{\varphi}_{0}\in L^{1}\left(  d\mu\right)  $, so it is proper. The
continuity of $\varphi$ implies that $\bar{\varphi}_{0}$ is l.s.c. thus
$\bar{\varphi}_{0}=\bar{\varphi}_{0}^{\ast\ast}.$ Applying \cite[Theorem
E.4.1.1, p238]{hiriart2004fundamentals} to the uniformly convex function
$\bar{\varphi}_{0}^{\ast}$ shows that $\bar{\varphi}_{0}^{\ast\ast}\in
C^{1}\left(  \mathbb{R}^{d}\right)  .$ Therefore $\bar{\varphi}_{0}\in
C^{1}\left(  \mathbb{R}^{d}\right)  $ which imlies that $\varphi\in
C^{1}\left(  \mathbb{R}^{d}\right)  .$

Using the notation $\left(  \ref{eq:Tg}\right)  ,$ we write $T_{\varphi
}=\nabla(h_{I}-\varphi),$ $B_{\varphi}=I-D^{2}\varphi.$ \cite[Theorem
7.6]{kim2024backward} indicates that $T_{\varphi}$ is a contracting convex
gradient, $(T_{\varphi})_{\#}\bar{\nu}=\nu$ and the forward projection has a
density if $\nu$ is absolutely continuous. If $f_{\bar{\nu}}$ is the density
of $\bar{\nu}$ whenever it exists, then the pushforward implies
\cite[Theorem~4.8(iii)]{villani2021topics}
\begin{equation}
f_{\bar{\nu}}(z)=f_{\nu}(T_{\varphi}(z)\det B_{\varphi}(z)\text{ for
Lebesgue-almost every }z\in\mathbb{R}^{d}. \label{eq:change}
\end{equation}
Throughout, we use finite nonnegative Borel versions of densities.

\subsection{Local domination of the densities}

\label{section:cancellation}

We will use the following consequence of separation for both $\Omega$ and
$D_{u}$.

\begin{lemma}
\label{lm:separation}If a probability with finite first moment assigns mass
one to a nonempty open convex set $G\subset\mathbb{R}^{d}$, then its mean $m$
lies in $G$.
\end{lemma}

\begin{proof}
Indeed, if $m\notin G$, the separation theorem \cite[Theorem~11.3]
{rockafellar1970convex} would yield a vector $v\neq0$ with $v\cdot y\leqslant
v\cdot m$ for all $y\in G$. For each $y\in G$ we have $y+tv\in G$ for all
sufficiently small $t>0$, since $G$ is open. Hence $v\cdot y<v\cdot m$ on $G$.
Integration against $y$ would yield the contradiction $v\cdot m<v\cdot m$.
\end{proof}

For source $\mu$ without moment assumptions, truncating the source is
required. This following lemma determines how much of $f_{\mu}$ we have to
keep when $\mu$ is partially modifed. It matters for the proof of Lemma
\ref{lemma:local}\ that $\left(  \ref{eq:change}\right)  $ holds
Lebesgue-almost everywhere. After cancellation in the proof, the source can
still charge $\{f_{\bar{\nu}}=0\}$, a set of $\bar{\nu}$-measure zero.

\begin{lemma}
\label{lemma:local}Let $d\geqslant1$ and let $\mu=f_{\mu}dx$, $\nu=f_{\nu}dy$
and the open convex set $\Omega\subset\mathbb{R}^{d}$ satisfy the assumptions
of Theorem~\ref{theorem:ratio}. Assume $\nu\in\mathcal{P}_{2}(\mathbb{R}^{d}
)$. Let $\sigma=f_{\sigma}dx\in\mathcal{P}_{2}(\mathbb{R}^{d})$ have full
support and let $\bar{\nu}=f_{\bar{\nu}}dz$ be the forward projection of $\nu$
onto the convex order cone dominating $\sigma$. Suppose that $E,U\subset
\mathbb{R}^{d}$ are Borel sets with $E+\left(  \Omega-\Omega\right)  \subset
U$, where $\Omega-\Omega=\left\{  y^{\prime}-y:y,y^{\prime}\in\Omega\right\}
$. If $f_{\sigma}=f_{\mu}$ Lebesgue-almost everywhere on $U$, then
\begin{equation}
f_{\bar{\nu}}\geqslant f_{\mu}\text{ Lebesgue-almost everywhere on }E.
\label{eq:localdomination}
\end{equation}

\end{lemma}

\begin{proof}
\textbf{1}. First apply the discussion at the beginning of
Section~\ref{section:projection} to the pair $\sigma,\nu$, i.e. look for the
forward projection of $\nu$ onto the cone dominating $\sigma$ in the convex
order. There is a convex $\varphi\in C^{1}(\mathbb{R}^{d})$ with $1$-Lipschitz
gradient such that
\begin{equation}
T_{\varphi}=\nabla(h_{I}-\varphi),\qquad(T_{\varphi})_{\#}\bar{\nu}=\nu
,\qquad\int\varphi d\sigma=\int\varphi d\bar{\nu}.\label{eq:contact-pf}
\end{equation}
At differentiability points of $\nabla\varphi$ let $B_{\varphi}=I-D^{2}
\varphi$. By Lemma \ref{lem:contraction-matrix} and $\left(  \ref{eq:change}
\right)  $ we have $0\leqslant B_{\varphi}\leqslant I$ and
\[
f_{\bar{\nu}}=f_{\nu}(T_{\varphi})\det B_{\varphi}\text{ Lebesgue-almost
everywhere.}
\]
We prove by contradiction and suppose that $\left(  \ref{eq:localdomination}
\right)  $ does not hold. Since $0\in\Omega-\Omega$, we have $E\subset U$, so
$f_{\sigma}=f_{\mu}>f_{\bar{\nu}}$ on a subset of $E$ of positive Lebesgue
measure. Thus subtracting $\min(f_{\sigma},f_{\bar{\nu}})$ from the two
densities $f_{\sigma}$, $f_{\bar{\nu}}$ leaves equal positive masses
\[
\tau\triangleq1-\int\min\left(  f_{\sigma},f_{\bar{\nu}}\right)  dx=\tfrac
{1}{2}\int\left\vert f_{\sigma}-f_{\bar{\nu}}\right\vert dx>0,
\]
because $\min(f_{\sigma},f_{\bar{\nu}})=\left(  f_{\sigma}+f_{\bar{\nu}
}-\left\vert f_{\sigma}-f_{\bar{\nu}}\right\vert \right)  /2$. Hence the
remainders $f_{\sigma}-\min(f_{\sigma},f_{\bar{\nu}})$ and $f_{\bar{\nu}}
-\min(f_{\sigma},f_{\bar{\nu}})$, when normalized, still have finite second
moments because their densities are bounded by $f_{\sigma}/\tau,f_{\bar{\nu}
}/\tau$, respectively. To check that the remainders are in convex order, it
suffices to test globally Lipschitz convex $g$ \cite[Lemma~5.2]
{kim2024backward}. Each such $g$ has at most linear growth, thus $\int
g\min(f_{\sigma},f_{\bar{\nu}})dx$ is finite. We may therefore subtract $\int
g\min(f_{\sigma},f_{\bar{\nu}})dx$ from both sides of $\int gd\sigma
\leqslant\int gd\bar{\nu}$ and divide by $\tau$. So the normalized remainders
are indeed in convex order, Strassen's theorem now yields a martingale pair
$\left(  X,Z\right)  $ satisfying
\begin{equation}
X\sim\frac{f_{\sigma}-\min(f_{\sigma},f_{\bar{\nu}})}{\tau}dx,\qquad
Z\sim\frac{f_{\bar{\nu}}-\min(f_{\sigma},f_{\bar{\nu}})}{\tau}dx,\qquad
\mathbb{E}[Z\mid X]=X.\label{eq:residual}
\end{equation}
For our purpose any such coupling suffices. To identify the contact sets, let
$\pi_{x}$ be a regular conditional kernel of $Z$ given $X=x$, which exists in
our Euclidean setting. Since $\nabla\varphi$ is $1$-Lipschitz, $\left(
\ref{eq:growthdual}\right)  $ implies that $|\varphi|$ by has quadratic growth
at most, so $\varphi(X)$ and $\varphi(Z)$ are integrable. By the contact
condition $\left(  \ref{eq:contact-pf}\right)  $,
\begin{equation}
\mathbb{E}\varphi(Z)-\mathbb{E}\varphi(X)=\frac{1}{\tau}\left(  \int\varphi
d\bar{\nu}-\int\varphi d\sigma\right)  =0.\label{eq:same-integral}
\end{equation}
\textbf{2}. We now show that $T_{\varphi}$ acts by the same translation at
both ends of almost every transition, as in \cite[(2.4-6)]
{gozlan2026presenting}. Following \cite[(13)]{gozlan2025quadratic}, let
$D_{\varphi}(x)$ consist of those $z$ for which $t\mapsto\varphi(x+t(z-x))$ is
linear on an open interval containing $[0,1]$. The distributions in $\left(
\ref{eq:residual}\right)  $ have finite first moments, are in convex order and
have the same finite integral on $\varphi$ by $\left(  \ref{eq:same-integral}
\right)  $. Hence \cite[Proposition~5(i)]{gozlan2025quadratic} shows that
$\pi_{x}(\overline{D_{\varphi}(x)})=1$ for almost every $x$ under the distribution of
$X$. By \cite[Lemma~4(v)]{gozlan2025quadratic}, $\partial\varphi
(z)=\partial\varphi(x)$ on $D_{\varphi}(x)$. Since $\varphi$ is $C^{1}$, this
says $\nabla\varphi(z)=\nabla\varphi(x)$, and the continuity of $\nabla
\varphi$ extends the equality to $\overline{D_{\varphi}(x)}$. Combing the
subdifferential inequalities at $x,z,$ we have $\varphi(z)=\varphi
(x)+\nabla\varphi(x)\cdot(z-x)$. Since $\pi_{x}$ has mean $x,$ we have
\begin{equation}
\mathbb{E}\left[  \varphi(Z)\mid X\right]  =\varphi\left(  X\right)
,\qquad\nabla\varphi\left(  Z\right)  =\nabla\varphi\left(  X\right)
\quad\text{almost surely}.\label{eq:saturation}
\end{equation}
We next try to obtain strict inequalities in opposite directions at the two
ends $x,$ $z$. On $\left\{  f_{\sigma}\leqslant f_{\bar{\nu}}\right\}  $ we
have $\min(f_{\sigma},f_{\bar{\nu}})=f_{\sigma}$, whereas on $\left\{
f_{\bar{\nu}}\leqslant f_{\sigma}\right\}  $ we have $\min(f_{\sigma}
,f_{\bar{\nu}})=f_{\bar{\nu}}$. Thus by $\left(  \ref{eq:residual}\right)  $
\[
\mathbb{P}\left(  f_{\sigma}(X)\leqslant f_{\bar{\nu}}(X)\right)  =\frac
{1}{\tau}\int_{\{f_{\sigma}\leqslant f_{\bar{\nu}}\}}\left[  f_{\sigma}
-\min(f_{\sigma},f_{\bar{\nu}})\right]  dx=0,
\]
\[
\mathbb{P}\left(  f_{\bar{\nu}}(Z)\leqslant f_{\sigma}(Z)\right)  =\frac
{1}{\tau}\int_{\{f_{\bar{\nu}}\leqslant f_{\sigma}\}}\left[  f_{\bar{\nu}
}-\min(f_{\sigma},f_{\bar{\nu}})\right]  dz=0.
\]
Conditioning on $X$ in the second identity we have
\[
0=\mathbb{P}\left(  f_{\bar{\nu}}(Z)\leqslant f_{\sigma}(Z)\right)
=\mathbb{E}\left[  \pi_{X}(f_{\bar{\nu}}\leqslant f_{\sigma})\right]  .
\]
So $\pi_{X}\left(  f_{\bar{\nu}}\leqslant f_{\sigma}\right)  $ must vanish
almost surely. Hence the above equation is interpreted as follows. For almost
every $x$ under the distribution of $X$,
\begin{equation}
f_{\sigma}(x)>f_{\bar{\nu}}(x),\qquad f_{\sigma}(z)<f_{\bar{\nu}}
(z)\quad\text{for }\pi_{x}\text{-almost every }z.\label{eq:opposite}
\end{equation}
\textbf{3}. Let $N$ be the Borel null set $N$ outside which $\nabla\varphi$ is
differentiable, $\left(  \ref{eq:change}\right)  $ holds and $f_{\sigma
}=f_{\mu}$ on $U$. The two marginals in $\left(  \ref{eq:residual}\right)  $
have densities, so
\[
\mathbb{P}(X\in N)=0,\qquad\mathbb{E}[\pi_{X}(N)]=\mathbb{P}(Z\in N)=0.
\]
Moreover
\[
\mathbb{E}\int\left\vert z\right\vert ^{2}d\pi_{X}(z)=\mathbb{E}|Z|^{2}
<\infty.
\]
Thus $\pi_{x}(N)=0$ and $\pi_{x}$ has finite second moment for almost every
$x$ under the distribution of $X$. Since $f_{\sigma}>f_{\bar{\nu}}$ on a subset of $E$
of positive Lebesgue measure, we have, by the first marginal in $\left(
\ref{eq:residual}\right)  $, that
\[
\mathbb{P}(X\in E)=\frac{1}{\tau}\int_{E\cap\{f_{\sigma}>f_{\bar{\nu}}
\}}(f_{\sigma}-f_{\bar{\nu}})dx>0.
\]
We can therefore find and fix any $x\in E\setminus N$ satisfying $\left(
\ref{eq:opposite}\right)  $ such that $\pi_{x}$ has mean $x$, finite second
moment and $\pi_{x}(N)=0$, and both identities in $\left(  \ref{eq:saturation}
\right)  $ hold conditionally at $x$. In particular $\pi_{x}(\{x\})=0$ by
$\left(  \ref{eq:opposite}\right)  $. Since $\pi_{x}$ has mean $x$, this
implies that $\pi_{x}$ is not a point mass.

\textbf{4}. Our next goal is to place both $T_{\varphi}(x)$ and $T_{\varphi
}(z)$ in $\Omega$. Set $u=\nabla\varphi(x)$. By $\left(  \ref{eq:saturation}
\right)  $,
\[
T_{\varphi}(x)=x-u\text{ and }T_{\varphi}(z)=z-u\text{ for }\pi_{x}
\text{-almostevery }z.
\]
By $\left(  \ref{eq:opposite}\right)  $, $f_{\bar{\nu}}(z)>f_{\sigma
}(z)\geqslant0$ at almost every such $z$. Since $f_{\nu}$ vanishes outside
$\Omega$, $\left(  \ref{eq:change}\right)  $ implies $z-u\in\Omega$. The image
of $\pi_{x}$ under $z\mapsto z-u$ has finite first moment and mean $x-u$ by
$\left(  \ref{eq:residual}\right)  $. The convex separation (Lemma
\ref{lm:separation}) therefore implies that $x-u\in\Omega$. Therefore, for
$\pi_{x}$-almost every $z$,
\begin{equation}
z-x=(z-u)-(x-u)\in\Omega-\Omega,\qquad\left\vert z-x\right\vert \leqslant
\operatorname{diam}(\Omega).\label{eq:diameter}
\end{equation}
Since $x\in E$, we obtain $z\in U$. In particular $f_{\sigma}(x)=f_{\mu}(x)$
and $f_{\sigma}(z)=f_{\mu}(z)$ for $\pi_{x}$-almost every $z$. We can now
compare the translated density ratio. By $\left(  \ref{eq:change}\right)  $
and $\left(  \ref{eq:opposite}\right)  $,
\[
f_{\nu}\left(  x-u\right)  \det B_{\varphi}\left(  x\right)  =f_{\bar{\nu}
}\left(  x\right)  <f_{\sigma}\left(  x\right)  =f_{\mu}\left(  x\right)  ,
\]
\[
f_{\nu}\left(  z-u\right)  \det B_{\varphi}\left(  z\right)  =f_{\bar{\nu}
}\left(  z\right)  >f_{\sigma}\left(  z\right)  =f_{\mu}\left(  z\right)  ,
\]
Since $x-u,z-u\in\Omega$, both $f_{\nu}(x-u)$ and $f_{\nu}(z-u)$ are positive.
Using $0\leqslant B_{\varphi}\leqslant I,$ we obtain
\begin{equation}
\det B_{\varphi}(x)<R_{u}(x),\qquad R_{u}(z)<\det B_{\varphi}(z)\leqslant
1\quad\text{for }\pi_{x}\text{-almost every }z,\label{eq:strict}
\end{equation}
where $R_{u}(y)=f_{\mu}(y)/f_{\nu}(y-u)$ for $y\in u+\Omega$. Let
$D_{u}=\{y\in u+\Omega:R_{u}(y)<1\}$ as in $\left(  \ref{eq:region}\right)  $.
The continuity of $R_{u}$ and the convexity assumption imply that $D_{u}$ is
open and convex. By $\left(  \ref{eq:strict}\right)  ,$ $D_{u}$ has full
$\pi_{x}$-measure. Applying the convex separation Lemma \ref{lm:separation} to
$\pi_{x}$ and $D_{u}$, we obtain $x\in D_{u}$, so
\begin{equation}
\det B_{\varphi}(x)<R_{u}(x)<1.\label{eq:detB-strict}
\end{equation}

\textbf{5}. To apply Lemma~\ref{lemma:jacobian} to $\pi_{x}$, we first verify
its conditions. The proceeding has proved that $\pi_{x}$ is not a point mass,
has finite second moment and mean $x$. By $\left(  \ref{eq:saturation}\right)
$, $\varphi$ satisfies $\left(  \ref{eq:Jansen-equality}\right)  $. The choice
of $x$ outside $N$ with $\pi_{x}(N)=0$ ensures that $\nabla\varphi$ is
differentiable at $x$ and $\pi_{x}$-almost everywhere. So
Lemma~\ref{lemma:jacobian} applies to $\varphi$ and $\pi_{x}.$ For $d=1$, we
therefore have $B_{\varphi}(x)=1$, contradicting $\left(  \ref{eq:detB-strict}
\right)  $. For $d\geqslant2$, let $k=d-1$ and use $\Phi_{k}$ from $\left(
\ref{eq:Phi}\right)  $. Lemma~\ref{lemma:jacobian} indicates
\begin{equation}
\int\Phi_{k}\left(  \det B_{\varphi}\left(  z\right)  \right)  d\pi
_{x}(z)\leqslant\Phi_{k}\left(  \det B_{\varphi}\left(  x\right)  \right)
<\infty.\label{eq:conditionaljacobian}
\end{equation}
By $\left(  \ref{eq:strict}\right)  $, the integrand in $\left(
\ref{eq:conditionaljacobian}\right)  $ strictly dominates $\Phi_{k}(R_{u}(z))$
$\pi_{x}$-almost surely. Both functions are therefore integrable. Applying
Jensen's inequality with the convex function in $\left(  \ref{eq:test}\right)
$ on $D_{u}$ yields
\[
\Phi_{k}(R_{u}(x))\leqslant\int\Phi_{k}(R_{u}(z))d\pi_{x}(z)<\int\Phi_{k}(\det
B_{\varphi}(z))d\pi_{x}(z).
\]
Together with $\left(  \ref{eq:conditionaljacobian}\right)  $ this yields
$\Phi_{k}(R_{u}(x))<\Phi_{k}(\det B_{\varphi}(x))$, contradicting $\left(
\ref{eq:strict}\right)  $ at $x$ since $\Phi_{k}$ is increasing.
\end{proof}

\subsection{Bounded targets without source moment assumptions}

\label{section:bounded}For bounded $\Omega$, the set $\Omega-\Omega$ lies in
the closed ball of radius $\operatorname{diam}(\Omega)$ about zero. Thus the
assumption on $E,U$ in Lemma~\ref{lemma:local} can be met on arbitrarily large
balls, even if $\mu$ has infinite second moment. We replace the source tail
outside a ball and apply Lemma~\ref{lemma:local} on a smaller ball. To pass to
the limit we need the following compactness statement, also used when we
truncate the target.

\begin{lemma}
\label{lemma:limit}Let $d\geqslant1$ and let $\mu$ be a probability measure on
$\mathbb{R}^{d}$. If $T_{j}$ are $1$-Lipschitz gradients of convex
$C^{1}\left(  \mathbb{R}^{d}\right)  $ functions and $(T_{j})_{\#}\mu$
converge weakly to a probability measure $\nu$, then up to a subsequence
$(T_{j})_{\#}\mu$ converges locally uniformly to a $1$-Lipschitz gradient $T$
of some convex function so that $T_{\#}\mu=\nu$.
\end{lemma}

\begin{proof}
\textbf{1}. Choose $r,s>0$ with
\[
\mu\left(  B\left(  0,r\right)  \right)  >2/3\text{ and }\nu\left(  B\left(
0,s\right)  \right)  >2/3.
\]
Since $B(0,s)$ is open, the Portmanteau theorem implies $(T_{j})_{\#}
\mu(B(0,s))>1/2$ for all large $j$. Then $B(0,r)$ and $T_{j}^{-1}(B(0,s))$
have
\[
\mu\left(  B\left(  0,r\right)  \right)  +\mu\left(  T_{j}^{-1}\left(
B\left(  0,s\right)  \right)  \right)  >1.
\]
So the two sets have non-empty intersection. Taking $x_{j}$ in their
intersection, we have
\[
\left\vert T_{j}(0)\right\vert \leqslant\left\vert T_{j}(0)-T_{j}
(x_{j})\right\vert +\left\vert T_{j}(x_{j})\right\vert \leqslant\left\vert
x_{j}\right\vert +\left\vert T_{j}(x_{j})\right\vert \leqslant r+s.
\]
Thus for large $j$,
\[
\left\vert T_{j}(x)\right\vert \leqslant r+s+\left\vert x\right\vert .
\]
So the maps are locally uniformly bounded. The maps are also equicontinuous by
their common Lipschitz constant. Therefore the Arzel\`{a}-Ascoli theorem
applies on each closed ball, coordinate by coordinate. The usual diagonal
extraction then yields a locally uniform limit $T$ with $\operatorname{Lip}
\left(  T\right)  \leqslant1$. Up to a subsequence, we assume $T_{j}$
converges to $T$ locally uniformly.

\textbf{2}. To see that $T$ is a convex gradient, let $\varphi_{j}$ be the
convex potentials $\varphi_{j}$ of $T_{j}$ normalized so that $\varphi
_{j}(0)=0$. By integration along segments, we have
\[
\varphi_{j}(x)=\int_{0}^{1}T_{j}(tx)\cdot xdt\rightarrow\varphi(x)=\int
_{0}^{1}T(tx)\cdot xdt.
\]
Since pointwise convergence preserves convexity, $\varphi$ is convex. Writing
out the subdifferential inequalities of $\varphi_{j}$ at $x$ and $x+h$, we
obtain
\[
0\leqslant\varphi_{j}\left(  x+h\right)  -\varphi_{j}\left(  x\right)
-T_{j}\left(  x\right)  \cdot h\leqslant\left(  T_{j}\left(  x+h\right)
-T_{j}\left(  x\right)  \right)  \cdot h\leqslant\left\vert h\right\vert
^{2}.
\]
Sending $j\rightarrow\infty$ yields
\[
0\leqslant\varphi\left(  x+h\right)  -\varphi\left(  x\right)  -T\left(
x\right)  \cdot h\leqslant\left\vert h\right\vert ^{2}.
\]
Dividing both sides by $|h|$ for $h\neq0$ shows that $\nabla\varphi=T$.
Finally, for every bounded continuous $\xi$, the weak convergence of
$(T_{j})_{\#}\mu$ indicates that
\[
\int\xi(T)d\mu=\lim_{j}\int\xi(T_{j})d\mu=\int\xi d\nu.
\]
Thus $T_{\#}\mu=\nu$.
\end{proof}

We now prove Theorem~\ref{theorem:ratio} for the case with target domain
$\Omega$ being bounded$.$ Note that in the proof, for the construction of the
forward convex-order projection we still assume that $\nu$ has finite second
moment, but we do not assume that the source $\mu$ has finite second moment.

\begin{proof}
[Proof of Theorem~\ref{theorem:ratio} for bounded $\Omega$]Let $\mu=f_{\mu}dx$
and $\nu=f_{\nu}dy$ satisfy the assumptions of Theorem~\ref{theorem:ratio}
with $D=\operatorname{diam}(\Omega)<\infty$. For each integer $j>D$, define
$f_{\mu_{j}}=f_{\mu}$ on $B\left(  0,j\right)  $ and give $f_{\mu_{j}}$ a
Gaussian tail of the same mass outside the ball,
\[
f_{\mu_{j}}\left(  x\right)  =f_{\mu}\left(  x\right)  \text{ if }x\in
B\left(  0,j\right)  ,\text{ otherwise }f_{\mu_{j}}(x)=e^{-|x|^{2}}\frac
{\int_{\left\vert z\right\vert \geqslant j}f_{\mu}(z)dz}{\int_{\left\vert
z\right\vert \geqslant j}e^{-\left\vert z\right\vert ^{2}}dz}.
\]
The two integrals are finite and positive. Thus $f_{\mu_{j}}dx$ has full
support and mass one. Its second moment is finite by boundedness of the ball
and Gaussian decay outside. The target also has finite second moment since
$\Omega$ is bounded. For the pair $(f_{\mu_{j}}dx,\nu)$, let $\bar{\nu}
_{j}=f_{\bar{\nu}_{j}}dz$ solve $\left(  \ref{eq:projection}\right)  $. The
preceding moment and support checks allow us to choose a convex $C^{1}$
potential $g_{j}$ as in Section~\ref{section:projection}. Then $T_{j}
=\nabla(h_{I}-g_{j})$ is a contracting convex gradient with $(T_{j})_{\#}
\bar{\nu}_{j}=\nu$. For $x\in B(0,j-D)$ and $y,z\in\Omega$, we have
\[
\left\vert x+\left(  y-z\right)  \right\vert \leqslant\left\vert x\right\vert
+\left\vert y-z\right\vert <\left(  j-D\right)  +D=j.
\]
Thus
\[
B(0,j-D)+(\Omega-\Omega)\subset B(0,j).
\]
Applying Lemma~\ref{lemma:local} with $E=E_{j}\triangleq B(0,j-D)$ and
$U=B(0,j)$, we get
\[
f_{\bar{\nu}_{j}}\geqslant f_{\mu}\text{ Lebesgue-almost everywhere on }E_{j}.
\]
Let $\lambda_{j}=\mu|_{E_{j}}$ be the restriction of $\mu$ to $E_{j}$ without
normalizing. Then $\lambda_{j}$ is submeasure dominated by both $\mu$ and
$\bar{\nu}_{j},$ that is
\[
\lambda_{j}\left(  F\right)  \leqslant\mu\left(  F\right)  \text{ and }
\lambda_{j}\left(  F\right)  \leqslant\bar{\nu}_{j}\left(  F\right)  \text{
for any Borel set }F.
\]
The construction of $T_{j}$ then yields,
\[
\left(  T_{j}\right)  _{\#}\mu\left(  F\right)  -\nu\left(  F\right)  =\left(
\mu-\lambda_{j}\right)  \left(  T_{j}^{-1}F\right)  -\left(  \eta_{j}
-\lambda_{j}\right)  \left(  T_{j}^{-1}F\right)  .
\]
The two terms on the right side belong to the nonnegative interval $\left[
0,\mu\left(  E_{j}^{c}\right)  \right]  $, whence
\[
\sup_{F\text{ Borel}}|\left(  T_{j}\right)  _{\#}\mu\left(  F\right)
-\nu\left(  F\right)  |\leqslant\mu\left(  E_{j}^{c}\right)  \rightarrow
0\text{ as }j\rightarrow\infty.
\]
This shows convergence in total variation, hence weak convergence. The maps
$T_{j}$ are contracting gradients of convex potentials, so
Lemma~\ref{lemma:limit} yields a contracting map $T$ that transports $\mu$ to
$\nu$. Since $\mu$ has a density, the $T$ is the $\mu$-almost everywhere
unique monotone transport map.
\end{proof}

\subsection{The maximum of the source density}

\label{section:maxima}When $\Omega$ is unbounded, restricting target measure
to a bounded convex subset and renormalizing the restriction would change the
threshold in $D_{u}=\left\{  R_{u}<1\right\}  $. Instead we shall use a
different strategy that raises both densities to a common power. To compensate
changes of mass we need the target to have a strictly higher peak.

\begin{lemma}
\label{lemma:maxima} Let $d\geqslant1$ and let $\Omega\subset\mathbb{R}^{d}$
be unbounded, open and convex. Let $\mu=f_{\mu}dx$ and $\nu=f_{\nu}dy$ be
probabilities with positive continuous densities on $\mathbb{R}^{d}$ and
$\Omega$, respectively, and $f_{\nu}=0$ outside $\Omega$. Suppose that for every
$u\in\mathbb{R}^{d}$ the set $D_{u}$ in $\left(  \ref{eq:region}\right)  $ is
convex. Then $f_{\mu}$ attains a maximum. Unless the two distributions are translates
of each other,
\begin{equation}
\max_{x\in\mathbb{R}^{d}}f_{\mu}\left(  x\right)  <\sup_{y\in\Omega}f_{\nu
}\left(  y\right)  . \label{eq:peakgap}
\end{equation}

\end{lemma}

\begin{proof}
\textbf{1}. First we show that $f_{\mu}$ vanishes at infinity thus attains its
maximum over $\mathbb{R}^{d}$. Since $\Omega$ is unbounded, convex and has
nonempty interior, we infer that it has infinite Lebesgue measure. Thus
$\inf_{\Omega}f_{\nu}=0$ because $\int_{\Omega}f_{\nu}=1$. Given any
$\epsilon>0$, take $y\in\Omega$ with $f_{\nu}(y)<\epsilon$ and choose $r>0$
with $\overline{B}(y,r)\subset\Omega$. Let
\[
m=\min\left\{  f_{\nu}\left(  z\right)  :z\in\overline{B}\left(  y,r\right)
\right\}  .
\]
For all large $R>0,$ we have, whenever $\left\vert x\right\vert >R$, that
\[
\frac{1}{|B(0,r)|}\int_{B(0,r)}(f_{\mu}(x+v)+f_{\mu}(x-v))dv=\frac
{2}{|B(0,r)|}\int_{B(x,r)}f_{\mu}(z)dz<m.
\]
The average over $B(0,r)$ is less than $m$, so for some $v$ in this ball both
terms are less than $m$. Taking $u=x-y$, we have
\[
f_{\mu}(x\pm v)<m\leqslant f_{\nu}(y\pm v)=f_{\nu}(x\pm v-u).
\]
Thus $x+v,x-v\in D_{u}$, and their midpoint $x$ belongs to $D_{u}$ by
convexity. Hence
\begin{equation}
f_{\mu}(x)<f_{\nu}(y)<\epsilon\text{ for all }\left\vert x\right\vert >R.
\label{eq:f-mu-decay}
\end{equation}
Outside $\overline{B}(0,R)$ we therefore have $f_{\mu}(x)<f_{\mu}(0)$.
Continuity on the closed ball $\overline{B}(0,R)$ therefore yields a global
maximizer $x_{0}$ of $f_{\mu}.$

\textbf{2}. To prove $\left(  \ref{eq:peakgap}\right)  ,$ it is sufficient to
show that there is\thinspace$u_{0}\in\mathbb{R}^{d}$ such that $x_{0}-u_{0}
\in\Omega$ and
\begin{equation}
f_{\mu}(x_{0})<f_{\nu}(x_{0}-u_{0}). \label{eq:sufficient-comparison}
\end{equation}
So we consider the function, for $u\in\mathbb{R}^{d},$
\[
a_{u}(z)=\max\left\{  f_{\nu}(z-u)-f_{\mu}(z),0\right\}  ,\text{ }
z\in\mathbb{R}^{d}.
\]
Using $2\max\left\{  t,0\right\}  =\left\vert t\right\vert +t$ for
$t\in\mathbb{R}$ and that $f_{\nu},$ $f_{\mu}$ have equal integrals, we have
\begin{equation}
\int_{\mathbb{R}^{d}}a_{u}(z)dz=\frac{1}{2}\int_{\mathbb{R}^{d}}\left\vert
f_{\nu}(z-u)-f_{\mu}(z)\right\vert dz\leqslant1. \label{eq:bounded-a-integral}
\end{equation}
The integral must be positive, otherwise we would have $f_{\nu}(z-u)=f_{\mu
}(z)$ almost everywhere, contradicting the non-translating assumption. We try
to use the convex separation (Lemma \ref{lm:separation}) to obtain an $x_{0}$
satisfying $\left(  \ref{eq:sufficient-comparison}\right)  .$ By $\left(
\ref{eq:region}\right)  ,$ $\left\{  a_{u}>0\right\}  =D_{u}$ for every $u.$
The function $a_{u}(z)$ is thus a candiate density for the separation argument
to work. But its first moment $\int za_{u}\left(  z\right)  dz$ my be
infinite. To make it finite, we weight $a_{u}$ by $1/\left(  1+\left\vert
z-x_{0}\right\vert \right)  $ and consider the vector field
\[
b(u)=\int_{\mathbb{R}^{d}}\frac{z-x_{0}}{1+|z-x_{0}|}a_{u}(z)dz.
\]
We claim that $b$ has a zero. Substituting $z=y+u$,
\[
b(u)=\int_{\mathbb{R}^{d}}\frac{y+u-x_{0}}{1+\left\vert y+u-x_{0}\right\vert
}\max\left\{  f_{\nu}(y)-f_{\mu}(y+u),0\right\}  dy.
\]
The integrand is continuous in $u$ for every $y$ and has the integrable bound
\[
\max\left\{  f_{\nu}(y)-f_{\mu}(y+u),0\right\}  \leqslant\max\left\{  f_{\nu
}(y),0\right\}  \leqslant f_{\nu}(y),
\]
thus $b(u)$ is continuous by the dominated convergence theorem. By the decay
$\left(  \ref{eq:f-mu-decay}\right)  $ of $f_{\mu}$ at infinity, we also have
\[
\lim_{\left\vert u\right\vert \rightarrow\infty}b\left(  u\right)  \cdot
\frac{u}{\left\vert u\right\vert }=1,
\]
Hence there is $R>0$ so that $b(u)\cdot u>0$ on $\left\vert u\right\vert =R$.
If $b$ had no zero on $\overline{B}(0,R)$, the continuous map
\[
u\mapsto-R\frac{b\left(  u\right)  }{\left\vert b\left(  u\right)  \right\vert
},
\]
which maps $\overline{B}(0,R)$ to itself, would have a fixed point by
Brouwer's fixed point theorem. Such a point would satisfy
\[
\left\vert u\right\vert =R\text{ and }b(u)\cdot u=-R\left\vert b\left(
u\right)  \right\vert <0,
\]
a contradiction. Therefore, we can find $u_{0}\in\mathbb{R}^{d}$ such that
\[
b(u_{0})=\int_{\mathbb{R}^{d}}\frac{z-x_{0}}{1+|z-x_{0}|}a_{u_{0}}(z)dz=0.
\]
The function $a_{u_{0}}(z)/(1+|z-x_{0}|)$ has positive finite integral by
$\left(  \ref{eq:bounded-a-integral}\right)  $, adding the integral to the
above equation yields
\[
\int_{\mathbb{R}^{d}}\frac{za_{u_{0}}(z)}{1+|z-x_{0}|}dz=x_{0}\int
_{\mathbb{R}^{d}}\frac{a_{u_{0}}(z)}{1+|z-x_{0}|}dz.
\]
Let $\rho_{u_{0}}$ be the probability density proportional to $a_{u_{0}
}(z)/(1+|z-x_{0}|),$ then
\[
\int_{\mathbb{R}^{d}}z\rho_{u_{0}}\left(  z\right)  dz=x_{0}.
\]
Recall that $\left\{  a_{u_{0}}>0\right\}  =D_{u_{0}}.$ The continuity
assumption implies that $D_{u_{0}}$ is open, and it is also convex by
assumption. Hence $\rho_{u_{0}}$ is a probability density with finite first
moment and mean value $x_{0}$, and assigns all mass to the open convex set
$D_{u_{0}}.$ The convex separation (Lemma \ref{lm:separation}) therefore
proves $x_{0}\in D_{u}$, giving
\[
f_{\nu}\left(  x_{0}-u_{0}\right)  >f_{\mu}\left(  x_{0}\right)  .
\]
Since $f_{\mu}$ is positive, so $f_{\nu}\left(  x_{0}-u_{0}\right)  >0,$ and
indicating that $x_{0}-u_{0}\in\Omega.$ Thus we have proved $\left(
\ref{eq:sufficient-comparison}\right)  ,$ therefore $\left(  \ref{eq:peakgap}
\right)  $.
\end{proof}

\subsection{Truncation by a common power}

\label{section:nomoments}The remaining step toward a complete proof of
Theorem~\ref{theorem:ratio} is to match the masses without losing either
convexity condition. We first show that raising both densities to a common
power at least one preserves the convexity assumptions of
Theorem~\ref{theorem:ratio}. We then apply Lemma~\ref{lemma:maxima} to choose
the power and use the change of variables formula to return to the original densities.

Let $\beta>0$ and define
\begin{equation}
k_{\beta}(s)=\frac{1}{1-(1-1/s)^{\beta}}\text{ for }s>1. \label{eq:compose}
\end{equation}
The function has a useful composition property that, for any $\alpha\in\left(
0,1\right)  ,$
\begin{equation}
k_{\beta}\left(  \frac{1}{1-\alpha}\right)  =\frac{1}{1-\alpha^{\beta}}.
\label{eq:composition-prop}
\end{equation}
Indeed, let $s=\left(  1-a\right)  ^{-1}$, then $(1-1/s)^{\beta}=a^{\beta}$.
So the effect of composition amounts to raising the power of $\alpha.$ This
will useful for us. For example, if we know that the function
\begin{equation}
s\left(  x\right)  \triangleq\frac{1}{1-R_{u}^{1/(d-1)}} \label{eq:sx}
\end{equation}
is convex and assume $\beta\geqslant1$, then by Lemma
\ref{lem:composition-convexity}, the function
\begin{equation}
x\mapsto\frac{1}{1-R_{u}^{\beta/(d-1)}} \label{eq:test-power}
\end{equation}
would preserve convexity.

\begin{lemma}
\label{lem:composition-convexity}If $\beta\geqslant1,$ then $k_{\beta}(s)$ is
an increasing convex function of $s.$
\end{lemma}

\begin{proof}
Let $1-1/s=e^{-2t}$, so
\[
t=\frac{1}{2}\log(s/(s-1))>0.
\]
Then
\[
s=\frac{1+\coth t}{2},\qquad k_{\beta}(s)=\frac{1+\coth(\beta t)}{2}.
\]
By differentiating w.r.t. $t$,
\[
\frac{ds}{dt}=-\frac{1}{2\sinh^{2}t},\qquad\frac{d}{dt}k_{\beta}
(s)=-\frac{\beta}{2\sinh^{2}(\beta t)}.
\]
Dividing these identities and taking a logarithmic derivative yields
\[
k_{\beta}^{\prime}(s)=\beta\left[  \frac{\sinh t}{\sinh(\beta t)}\right]
^{2}>0,\qquad\frac{d}{dt}\log k_{\beta}^{\prime}(s)=2\left[  \coth
t-\beta\coth(\beta t)\right]  \leqslant0.
\]
Indeed, $\tanh$ vanishes at zero and is concave on $[0,\infty)$ since its
derivative $1-\tanh^{2}t$ is decreasing there. Applying the concavity of
$\tanh$ at $t=\beta^{-1}(\beta t)+(1-\beta^{-1})0$ indicates that $\tanh(\beta
t)\leqslant\beta\tanh t$, hence $\coth t\leqslant\beta\coth(\beta t)$. By the
chain rule,
\[
k_{\beta}^{\prime\prime}(s)=k_{\beta}^{\prime}(s)\left[  \frac{d}{dt}\log
k_{\beta}^{\prime}(s)\right]  \frac{dt}{ds}=4k_{\beta}^{\prime}(s)\sinh
^{2}t\left[  \beta\coth(\beta t)-\coth t\right]  \geqslant0.
\]
Hence $k_{\beta}\left(  s\right)  $ is increasing convex for $s>1$.
\end{proof}

The argument requires $\beta\geqslant1$ when we are showing $\tanh(\beta
t)\leqslant\beta\tanh t$ for all $t\in\lbrack0,\infty).$ In fact, the
inequality holds if and only if $\beta\geqslant1.$

\begin{proof}
[Completion of the proof of Theorem~\ref{theorem:ratio}]\textbf{1}. Take
$\mu=f_{\mu}dx,\nu=f_{\nu}dy$ as in Theorem~\ref{theorem:ratio} with $\Omega$
unbounded. If $\mu,\nu$ are translates of each other, the corresponding
translation is already a contracting convex gradient and the conclusion
follows by uniqueness of the monotone transport map. We now suppose that
$\mu,\nu$ are not translates of each other. Lemma~\ref{lemma:maxima} therefore
implies $\left(  \ref{eq:peakgap}\right)  $. Choose bounded open convex sets
$\Omega_{j}$ increasing to $\Omega$ with $\overline{\Omega}_{j}\subset\Omega$.
By $\left(  \ref{eq:peakgap}\right)  $ and continuity, there is $c>0$ and some
closed ball $B\subset\Omega$ of positive radius such that
\[
f_{\nu}\left(  y\right)  \geqslant c>\max_{x\in\mathbb{R}^{d}}f_{\mu}\left(
x\right)  \text{ on }B.
\]
By compactness, $B\subset\Omega_{j}$ for all large $j$. Since $f_{\nu}$ is
positive on the nonempty open set $\Omega\setminus\overline{\Omega_{j}}$,
\begin{equation}
\int_{\Omega_{j}}f_{\nu}\left(  y\right)  dy<1=\int_{\mathbb{R}^{d}}f_{\mu
}\left(  x\right)  dx\text{.}\label{eq:intermediate1}
\end{equation}
Since $c/\max f_{\mu}>1$, for sufficiently large $\beta>1$,
\[
|B|\left(  c/\max f_{\mu}\right)  ^{\beta}>1/\left(  \max f_{\mu}\right)  .
\]
Hence
\begin{equation}
\int_{\Omega_{j}}f_{\nu}^{\beta}\left(  y\right)  dy\geqslant|B|c^{\beta
}>\left(  \max f_{\mu}\right)  ^{\beta-1}=\max_{x\in\mathbb{R}^{d}}f_{\mu
}^{\beta-1}\left(  x\right)  \geqslant\int_{\mathbb{R}^{d}}f_{\mu}^{\beta
}\left(  x\right)  dx.\label{eq:intermediate2}
\end{equation}
Since $f_{\mu}$ is bounded on $\mathbb{R}^{d}$ by Lemma \ref{lemma:maxima} and
$f_{\nu}$ is bounded on the compact set $\Omega_{j},$\ the dominated
convergence theorem implies that both
\[
\theta\mapsto\int_{\Omega_{j}}f_{\nu}^{\theta}\left(  y\right)  dy\text{ and
}\theta\mapsto\int_{\mathbb{R}^{d}}f_{\mu}^{\theta}\left(  x\right)  dx
\]
are continuous in $\theta\in\left[  1,\beta\right]  .$ By $\left(
\ref{eq:intermediate1}\right)  \left(  \ref{eq:intermediate2}\right)  $ and
the intermediate value theorem there is a $\beta_{j}>1$ with
\begin{equation}
Z_{j}\triangleq\int_{\mathbb{R}^{d}}f_{\mu}^{\beta_{j}}\left(  x\right)
dx=\int_{\Omega_{j}}f_{\nu}^{\beta_{j}}\left(  y\right)
dy.\label{eq:equalmass}
\end{equation}
Since $Z_{j}$ is positive and finite, $f_{\mu}^{\beta_{j}}/Z_{j}$ and $f_{\nu
}^{\beta_{j}}\mathbf{1}_{\Omega_{j}}/Z_{j}$ are positive continuous densities
on their respective domains $\mathbb{R}^{d}$ and $\Omega_{j}.$ We now apply
the bounded target case of Theorem~\ref{theorem:ratio}, already proved in
Section \ref{section:bounded}, to these two densities $f_{\mu}^{\beta_{j}
}/Z_{j}$ and $f_{\nu}^{\beta_{j}}\mathbf{1}_{\Omega_{j}}/Z_{j}$, which are
bounded hence have finite second moments. The ratio in $\left(
\ref{eq:region}\right)  $ becomes $R_{u}^{\beta_{j}}$ and the strict sublevel
set is still $D_{u}.$ When $d\geqslant2$, the function in $\left(
\ref{eq:test}\right)  $ is convex by the assumption, hence by $\left(
\ref{eq:composition-prop}\right)  $ and Lemma \ref{lem:composition-convexity},
\[
\frac{1}{1-R_{u}^{\beta/(d-1)}}=k_{\beta}\left(  \frac{1}{1-R_{u}^{1/(d-1)}
}\right)
\]
is convex. Therefore all conditions of Theorem~\ref{theorem:ratio} are
satisfied. By the bounded target case proved in Section~\ref{section:bounded},
we obtain a contracting convex gradient $T_{j}$ satisfying
\[
(T_{j})_{\#}(f_{\mu}^{\beta_{j}}dx)=f_{\nu}^{\beta_{j}}\mathbf{1}_{\Omega_{j}
}dy,
\]
where we have multiplied both sides by $Z_{j}$. The equation means, for any
Borel measurable $\xi,$ that
\begin{equation}
\int_{\mathbb{R}^{d}}\xi\left(  T_{j}\left(  x\right)  \right)  f_{\mu}
^{\beta_{j}}\left(  x\right)  dx=\int_{\mathbb{R}^{d}}\xi\left(  y\right)
f_{\nu}^{\beta_{j}}\left(  y\right)  \mathbf{1}_{\Omega_{j}}\left(  y\right)
dy=\int_{\Omega_{j}}\xi\left(  y\right)  f_{\nu}^{\beta_{j}}\left(  y\right)
dy\label{eq:transport-omegaj}
\end{equation}

\textbf{2}. To change the weights back, we need to compare $f_{\mu}(x)$ with
$f_{\nu}(T_{j}(x))$. As in $\left(  \ref{eq:change}\right)  $, we have the
Lebesgue-almost everywhere equation,
\[
f_{\mu}^{\beta_{j}}\left(  x\right)  =f_{\nu}^{\beta_{j}}\left(  T_{j}\left(
x\right)  \right)  \mathbf{1}_{\Omega_{j}}(T_{j}\left(  x\right)  )\det
DT_{j}\left(  x\right)  \leqslant f_{\nu}^{\beta_{j}}(T_{j}\left(  x\right)
).
\]
The inequality uses that $DT_{j}$ is positive semidefinite with norm at most
one wherever it exists, so its eigenvalues lie in $\left[  0,1\right]  .$ The
positivity of $f_{\mu}$ also implies that $T_{j}(x)\in\Omega_{j}$
Lebesgue-almost all $x\in\mathbb{R}^{d}$. Since $\beta_{j}>1$, taking the
power $\left(  1-\beta_{j}\right)  /\beta_{j}$ yields
\[
f_{\mu}^{1-\beta_{j}}\left(  x\right)  \geqslant f_{\nu}^{1-\beta_{j}}
(T_{j}\left(  x\right)  ).
\]
For any Borel set $E$, it follows that
\begin{align*}
\left(  T_{j}\right)  _{\#}\mu\left(  E\right)   &  =\int_{\left\{  T_{j}\in
E\right\}  }f_{\mu}^{1-\beta_{j}}\left(  x\right)  f_{\mu}^{\beta_{j}}\left(
x\right)  dx\geqslant\int_{\left\{  T_{j}\in E\right\}  }f_{\nu}^{1-\beta_{j}
}(T_{j}\left(  x\right)  )f_{\mu}^{\beta_{j}}\left(  x\right)  dx\\
&  =\int_{E\cap\Omega_{j}}f_{\nu}^{1-\beta_{j}}\left(  y\right)  f_{\nu
}^{\beta_{j}}\left(  y\right)  dy=\nu\left(  E\cap\Omega_{j}\right)  .
\end{align*}
The equality on the second line uses $\left(  \ref{eq:transport-omegaj}
\right)  $ with $\xi\left(  y\right)  =f_{\nu}^{1-\beta_{j}}\left(  y\right)
.$

\textbf{3}. To pass to the limit, we subtracting $\nu(E)$ from the inequality
\[
\left(  T_{j}\right)  _{\#}\mu\left(  E\right)  -\nu\left(  E\right)
\geqslant\nu\left(  E\cap\Omega_{j}\right)  -\nu\left(  E\right)  =-\nu\left(
E\setminus\Omega_{j}\right)  .
\]
For the upper estimate, we have
\begin{align*}
\left(  T_{j}\right)  _{\#}\mu\left(  E\right)  -\nu\left(  E\right)   &
=\left[  1-(T_{j})_{\#}\mu(E^{c})\right]  -\left[  1-\nu(E^{c})\right]  \\
&  =\nu(E^{c})-(T_{j})_{\#}\mu(E^{c})\\
&  \leqslant\nu(E^{c})-\nu(E^{c}\cap\Omega_{j})=\nu(E^{c}\setminus\Omega_{j}).
\end{align*}
Combining the two estimates yields
\[
-\nu\left(  E\setminus\Omega_{j}\right)  \leqslant\left(  T_{j}\right)
_{\#}\mu\left(  E\right)  -\nu\left(  E\right)  \leqslant\nu\left(
E^{c}\setminus\Omega_{j}\right)  .
\]
Since $E\setminus\Omega_{j}$ and $E^{c}\setminus\Omega_{j}$ are both contained
in $\Omega_{j}^{c}$, taking the supremum over Borel sets we obtain
\[
\sup_{E\text{ Borel}}\left\vert (T_{j})_{\#}\mu(E)-\nu(E)\right\vert
\leqslant1-\nu\left(  \Omega_{j}\right)  \rightarrow0.
\]
Thus the pushforward $(T_{j})_{\#}\mu$ converge in total variation and hence
weakly to $\nu$. Since each $T_{j}$ is a contracting convex gradient,
Lemma~\ref{lemma:limit} yields the desired contracting monotone map $T$ that
transports $\mu$ to $\nu$. It is $\mu$-almost everywhere unique, since $\mu$
has a density.
\end{proof}

\section{Quadratic supports and sharp matrix bounds}

\label{section:powers}

For equal powers, the two curvature conditions in $\left(  \ref{eq:potentials}
\right)  $ imply quadratic supports on opposite sides of the roots. When the
supports have the same Hessian, their difference is affine. We use this
cancellation to prove parts~1 and~2 of
Theorem~\ref{theorem:studentcontraction}, first for general targets at
$p\geqslant d-1$ and then for Student targets at every $2p>d$. A linear change
of variables reduces Theorem~\ref{theorem:matrix} to these two comparisons.

\subsection{Quadratic supports with a common Hessian}

Fix $d\geqslant1$, $2p>d$, $H>0$ and $(\mu,\nu)\in\mathcal{C}_{p}(H,H)$ as in
$\left(  \ref{eq:laws}\right)  \left(  \ref{eq:potentials}\right)  $. For each
$u\in\mathbb{R}^{d}$, substituting in $\left(  \ref{eq:region}\right)  $ we
can write
\begin{equation}
R_{u}(x)=\left(  \frac{Q_{u}(x)}{P(x)}\right)  ^{p},\qquad D_{u}=\{x\in
u+\Omega:P(x)>Q_{u}(x)\},\label{eq:rootratio}
\end{equation}
where $Q_{u}(x)=Q(x-u)$ on $u+\Omega$.

In the log-concave perturbation example of Section \ref{section:logcomparison}
, $R_{u}^{1/(d-1)}$ is convex on $D_{u}$, but this can fail even for two
copies of a Student distribution. Indeed, let $d\geqslant3$, $p=d-1$ and
$P(x)=Q(x)=a_{p}(I)+|x|^{2}/2$. For $\left\vert u\right\vert =1$ and $t>1/2$,
the difference $P(tu)-Q_{u}(tu)=t-1/2$ is positive and
\[
R_{u}(tu)^{1/(d-1)}=1-\frac{t-1/2}{a_{p}(I)+t^{2}/2}.
\]
This function of $t$ approaches $1$ from below as $t\rightarrow\infty$, which
is impossible if $R_{u}^{1/(d-1)}$ is convex.

However, we will see that the reciprocal of $1-R_{u}^{1/(d-1)}$, i.e. the
function in $\left(  \ref{eq:test}\right)  ,$ is still convex under our
current setting. When $p=d-1$, the reciprocal in $\left(  \ref{eq:test}
\right)  $ is $P/(P-Q_{u})$. We will prove the convexity of this quotient by
replacing $P$ and $Q_{u}$ by quadratic functions. The function $k_{\beta}$ in
$\left(  \ref{eq:compose}\right)  $ will then allow us to increase the
exponents and preserve the convexity.

The following facts about quadratic functions will be used.

\begin{lemma}
\label{lem:2-convexity}The following convex properties hold.

(1) If, on a common convex domain, $g$ is nonnegative convex and $L$ is
positive concave, then $g^{2}/L$ is convex there.

(2) For a quadratic function of the form $V\left(  x\right)  =h_{H}\left(
x\right)  +b\cdot x+a$ with Hessian $H>0$ and $V\left(  x\right)  \geqslant0$
for all $x,$ $V(x)^{1/2}$ is convex.

(3) Let $V,$ $W$ be quadratic functions on $\mathbb{R}^{d}$ with a common
positive definite Hessian, and $V>0$, $W\geqslant0$ everywhere. Then $L=V-W$
is affine. On the half-space $\left\{  L>0\right\}  $, possibly empty or all
of $\mathbb{R}^{d}$, the function
\begin{equation}
\frac{1}{1-(W/V)^{1/2}} \label{eq:halfpowers}
\end{equation}
is convex.
\end{lemma}

\begin{proof}
\textbf{1}. Indeed,
\begin{equation}
\frac{g(x)^{2}}{L(x)}=\sup_{t\geqslant0}\left[  2tg(x)-t^{2}L(x)\right]  .
\label{eq:perspective}
\end{equation}
Completing the square yields
\[
\frac{g(x)^{2}}{L(x)}-2tg(x)+t^{2}L(x)=L(x)\left(  t-\frac{g(x)}{L(x)}\right)
^{2}.
\]
The right side vanishes at $t=g(x)/L(x)\geqslant0$. For each $t\geqslant0$ the
function $2tg-t^{2}L$ is convex. Taking the pointwise supremum therefore
proves the desired convexity.

\textbf{2}. Suppose the minimum of $V$ is attained at $z.$ Completing the
square, we have $V\left(  x\right)  =V(z)+h_{H}\left(  x-z\right)  $. Thus
\[
\sqrt{V(x)}=\left\vert \left(  \sqrt{V(z)},H^{1/2}(x-z)/\sqrt{2}\right)
\right\vert
\]
is convex as the norm of an affine map. This argument also covers $V(z)=0$.

\textbf{3}. The difference $L=V-W$ is affine because $V,$ $W$ have identical
Hessian. Restricting to $\left\{  L>0\right\}  ,$ we can write
\[
\frac{1}{1-(W/V)^{1/2}}=\frac{V+\sqrt{VW}}{V-W}=\frac{1}{2}+\frac{(\sqrt
{V}+\sqrt{W})^{2}}{2L}.
\]
Both square roots are convex by the second step. Applying the first step to
the quotient, we obtain the convexity of $1/(1-(W/V)^{1/2})$ on $\{L>0\}$.
\end{proof}

\begin{lemma}
\label{lemma:powers}Let $d\geqslant1$, $2p>d$, $H>0$ and $(\mu,\nu
)\in\mathcal{C}_{p}(H,H)$ with $P,Q$ and the open convex domain $\Omega$ as in
$\left(  \ref{eq:laws}\right)  \left(  \ref{eq:potentials}\right)  $. For each
$u\in\mathbb{R}^{d}$, let $Q_{u}(x)=Q(x-u)$ on $u+\Omega$. Then the set
$D_{u}$ in $\left(  \ref{eq:rootratio}\right)  $ is convex. If $d\geqslant2$
and $p\geqslant d-1$, the function in $\left(  \ref{eq:test}\right)  $ is
convex on $D_{u}$.
\end{lemma}

\begin{proof}
\textbf{1}. We first deduce concavity of $P-Q_{u}$ from $\left(
\ref{eq:potentials}\right)  $. \ Fix $u\in\mathbb{R}^{d}$, we have
\[
P(x)-Q_{u}(x)=(P-h_{H})(x)+(h_{H}-Q)(x-u)+u^{\mathsf{T}}Hx-h_{H}(u).
\]
The first two terms are concave by $\left(  \ref{eq:potentials}\right)  $, and
$u^{\mathsf{T}}Hx-h_{H}(u)$ is linear in $x$. The set $D_{u}$ in $\left(
\ref{eq:rootratio}\right)  $ is therefore convex.

\textbf{2}. For $d\geqslant2$ and $p\geqslant d-1$, we prove the convexity of
$P/\left(  P-Q_{u}\right)  $ by showing that is the envelope of a family of
convex functions on $D_{u}$. For any $x_{0}\in D_{u}$. Both $h_{H}-P$ and
$Q-h_{H}$ are finite convex functions on open convex domains. They have affine
minorants $\ell_{x_{0},1},\ell_{x_{0},2}$ touching them at $x_{0},x_{0}-u$,
respectively,
\[
V_{x_{0}}(x)\triangleq h_{H}(x)-\ell_{x_{0},1}\left(  x\right)  \geqslant
P(x)\text{ for }x\in\mathbb{R}^{d},
\]
\[
W_{x_{0}}(x)\triangleq h_{H}(x-u)+\ell_{x_{0},2}(x-u)\leqslant Q_{u}(x)\text{
for }x\in u+\Omega.
\]
Equality holds at $x=x_{0}$. The function
\[
L_{x_{0}}\left(  x\right)  =V_{x_{0}}\left(  x\right)  -W_{x_{0}}\left(
x\right)
\]
is affine thus convex. On $D_{u}$, $L_{x_{0}}\geqslant P-Q_{u}>0$, so we may
compare the quotients. Using the positivity of $P,Q_{u}$, we obtain
\[
\frac{P}{P-Q_{u}}-\frac{V_{x_{0}}}{L_{x_{0}}}=\frac{V_{x_{0}}Q_{u}-PW_{x_{0}}
}{(P-Q_{u})L_{x_{0}}}=\frac{(V_{x_{0}}-P)Q_{u}+P(Q_{u}-W_{x_{0}})}
{(P-Q_{u})L_{x_{0}}}\geqslant0.
\]
Equality still holds at $x=x_{0}$. Since $V_{a}\geqslant P>0$ on
$\mathbb{R}^{d}$ and $D^{2}V_{x_{0}}=H>0$, the minimum of $V_{x_{0}}$ is
positive. So $\sqrt{V_{x_{0}}}$ is well-defined and convex by Lemma
\ref{lem:2-convexity}, thus $V_{x_{0}}/L_{x_{0}}$ is convex again by Lemma
\ref{lem:2-convexity}. We have now proved that
\[
\frac{P(x)}{P(x)-Q_{u}(x)}=\sup_{x_{0}\in D_{u}}\frac{V_{x_{0}}(x)}{L_{x_{0}
}\left(  x\right)  }\text{ for }x\in D_{u},
\]
as a family of convex functions, thus $P/\left(  P-Q_{u}\right)  $ is convex.
Finally, since $0<P-Q_{u}<P$ on $D_{u}$, we have $P/\left(  P-Q_{u}\right)
>1$ on $D_{u}$. Recall $R_{u}$ from $\left(  \ref{eq:rootratio}\right)  .$
Since $R_{u}^{1/(d-1)}=\left(  Q_{u}/P\right)  ^{\beta}$ with $\beta=p/\left(
d-1\right)  \geqslant1,$ we obtain, by $\left(  \ref{eq:composition-prop}
\right)  $ and Lemma \ref{lem:composition-convexity}, that
\[
\frac{1}{1-R_{u}^{1/(d-1)}}=k_{\beta}\left(  \frac{1}{1-Q_{u}/P}\right)
=k_{\beta}\left(  \frac{P}{P-Q_{u}}\right)
\]
is convex. Note this is where we need $p\geqslant d-1$ so that the function
$k_{\beta}$ is increasing and convex on $(1,\infty)$, so the composition is
convex on $D_{u}$.
\end{proof}

The following applies Lemma~\ref{lemma:powers} to prove the contraction for
the case $p=q.$

\begin{proposition}
\label{proposition:common}Let $d\geqslant1$, $2p>d$, $p\geqslant d-1$ and
$H>0$. For every pair $(\mu,\nu)\in\mathcal{C}_{p}(H,H)$ with roots $P,Q$ on
$\mathbb{R}^{d},\Omega$ as in $\left(  \ref{eq:laws}\right)  \left(
\ref{eq:potentials}\right)  $, the monotone transport map from $\mu$ to $\nu$
is a $1$-Lipschitz gradient of a convex $C^{1}$ function.
\end{proposition}

\begin{proof}
Note that the finite convex differences in \ref{eq:potentials} are continuous
on their open domains. Hence $P^{-p}$ and $Q^{-p}$ are positive and continuous
on $\mathbb{R}^{d}$ and $\Omega$, respectively. The target density is zero outside
$\Omega$ by assumption. The remaining assumptions of
Theorem~\ref{theorem:ratio} are satisfied for every $u$ via
Lemma~\ref{lemma:powers}.
\end{proof}

\subsection{Nonnegative lower supports and Student targets}

\label{section:onto}

\begin{proposition}
\label{proposition:onto} Let $d\geqslant1$, $2p>d$, $H>0$ and $(\mu,\nu
)\in\mathcal{C}_{p}(H,H)$, with $P$, $Q$ and the open convex domain $\Omega$
as in $\left(  \ref{eq:laws}\right)  \left(  \ref{eq:potentials}\right)  $.
Suppose on $\Omega$ that $Q$ is the supremum of a nonempty family of quadratic
functions $a+h_{H}\left(  x-z\right)  $ indexed by $a\geqslant0$ and
$z\in\mathbb{R}^{d}$. Then for every $u\in\mathbb{R}^{d}$, $D_{u}$ in $\left(
\ref{eq:rootratio}\right)  $ is convex and, if $d\geqslant2$, the function in
$\left(  \ref{eq:test}\right)  $ is convex on $D_{u}$. In particular, the
monotone transport map from $\mu$ to $\nu$ is a contraction.

\begin{remark}
To have $2p>d,$ it is sufficient to require $p>1/2$, since all that we need is
$2p/(d-1)>1$ whenever $d\geqslant2,$ which is immediate in this dimensional range.
\end{remark}
\end{proposition}

\begin{proof}
Fix any $u\in\mathbb{R}^{d},$ let $Q_{u}(x)=Q(x-u)$ on $u+\Omega$. The finite
convex differences in $\left(  \ref{eq:potentials}\right)  $ are continuous on
their open domains. Thus $P^{-p}$ and $Q^{-p}$ satisfy the density assumptions
of Theorem~\ref{theorem:ratio}. Lemma~\ref{lemma:powers} shows the convexity
of $D_{u}$ .

Assume $d\geqslant2$ and $D_{u}\neq\varnothing$, otherwise no further proof is
required. At any $x\in\mathbb{R}^{d}$, $h_{H}-P$ is the pointwise supremum of
all supporting line $\ell\left(  x\right)  $ that touches itself at $x$. Let
\[
V_{\ell}\left(  x\right)  =h_{H}\left(  x\right)  -\ell\left(  x\right)
,\text{ }x\in\mathbb{R}^{d}.
\]
and
\[
W_{a,z}(x)=a+h_{H}(x-u-z),\text{ }x\in\mathbb{R}^{d},\text{ }a,z\in
\mathbb{R}^{d}.
\]
For every $x\in D_{u}$,
\begin{equation}
0\leqslant\frac{W_{a,z}(x)}{V_{\ell}\left(  x\right)  }\leqslant\frac
{Q_{u}(x)}{P(x)}<1. \label{eq:QuP-less1}
\end{equation}
For the continuous and increasing function
\[
\psi\left(  t\right)  =\frac{1}{1-\sqrt{t}}\text{ on }[0,1),
\]
we have
\[
\psi\left(  \frac{Q_{u}(x)}{P(x)}\right)  =\sup_{\ell,\left(  a,z\right)
}\psi\left(  \frac{W_{a,z}(x)}{V_{\ell}\left(  x\right)  }\right)  .
\]
Here the supremum is taken over all supporting line $\ell\left(  x\right)  $
that touches $h_{H}-P$ at $x,$ and $a,z\in\mathbb{R}^{d}.$ Since each
$\psi\left(  W_{a,z}/V_{\ell}\right)  $ is convex on $D_{u}$ by Lemma
\ref{lem:2-convexity}$,$ we obtain that $\psi\left(  Q_{u}/P\right)  $ is
convex on $D_{u}$ as the pointwise supremum of a family of convex functions.
By $\left(  \ref{eq:QuP-less1}\right)  ,$ $\psi\left(  Q_{u}/P\right)  >1$ on
$D_{u}.$ Recall $R_{u}$ from $\left(  \ref{eq:rootratio}\right)  .$ For
$\beta=2p/\left(  d-1\right)  >1$, by $\left(  \ref{eq:composition-prop}
\right)  $ and Lemma \ref{lem:composition-convexity}, we have
\[
\frac{1}{1-R_{u}^{1/(d-1)}}=k_{\beta}\left(  \psi\left(  \frac{Q_{u}}
{P}\right)  \right)
\]
is convex.\ Theorem~\ref{theorem:ratio} therefore yields the contraction.
\end{proof}

We now prove the contractions for Student distributions.

\begin{proof}
[Proof of Theorem~\ref{theorem:studentcontraction}]\textbf{1}. Fix
$d\geqslant1$, $2p>d$, $H>0$ and $\mu\in\mathcal{S}_{p}(H)$. The Student
target $Q=$ $a_{p}(H)+h_{H}$ is itself a positive quadratic. Hence
Proposition~\ref{proposition:onto} applies directly.

\textbf{2}. Assume $p\geqslant d-1$ and take $\nu$ in the weak closure of
$\mathcal{T}_{p}(H)$. We can thus choose $\nu_{j}\in\mathcal{T}_{p}(H)$
converging weakly to $\nu$. By Proposition~\ref{proposition:common} there are
contracting gradients $T_{j}$ of convex $C^{1}\left(  \mathbb{R}^{d}\right)  $
functions with $(T_{j})_{\#}\mu=\nu_{j}$. Hence Lemma~\ref{lemma:limit}
produces a contracting convex gradient which transports $\mu$ to $\nu$. The
absolute continuity of $\mu$ identifies it with the monotone transport map of
Definition \ref{def:monotone-transport}.
\end{proof}

\subsection{The matrix criterion and unequal curvature bounds}

\label{section:matrixcomparison}We now seek a derivative bound $DT\leqslant M$
for a positive definite matrix $M$. Simply multiplying a convex gradient
$\nabla\psi$ by $M$ need not preserve the gradient property, since $MD^{2}
\psi$ can fail to be symmetric. The Jacobian factors in the two densities then
contribute one determinant to the ratio.

\begin{proposition}
\label{proposition:matrixcriterion}Let $d\geqslant1$ and $M$ be positive
definite. Let $\mu=f_{\mu}dx$ and $\nu=f_{\nu}dy$ be probabilities with
$f_{\mu}>0$ continuous on $\mathbb{R}^{d}$ and $f_{\nu}>0$ on a nonempty open
convex set $\Omega\subset\mathbb{R}^{d}$ with $f_{\nu}=0$ outside $\Omega$. For
every $u\in\mathbb{R}^{d}$ define
\begin{equation}
R_{M,u}\left(  x\right)  =\frac{f_{\mu}\left(  x\right)  }{\left(  \det
M\right)  f_{\nu}\left(  Mx-u\right)  }\text{ whenever }Mx-u\in\Omega,
\label{eq:RMu}
\end{equation}
and
\[
D_{M,u}=\left\{  x:Mx-u\in\Omega,\ R_{M,u}\left(  x\right)  <1\right\}  .
\]
Suppose that for every $u$, $D_{M,u}$ is convex and, if $d\geqslant2$,
$1/(1-R_{M,u}^{1/(d-1)})$ is convex on $D_{M,u}$. Then the monotone transport
map between $\mu,$ $\nu$ has a representative $T=\nabla\varphi$ with $\varphi$
being convex and $C^{1}$ on $\mathbb{R}^{d}$. In addition, $h_{M}-\varphi$ is
convex,
\[
0\leqslant DT(x)\leqslant M,\text{ for Lebesgue-almost every }x,
\]
and
\[
\operatorname{Lip}\left(  T\right)  \leqslant\lambda_{\max}\left(  M\right)
.
\]

More precisely, let $L=M^{1/2}$ and $S=\operatorname{inv}(L)$. There is a
convex $\psi\in C^{1}(\mathbb{R}^{d})$ whose gradient is a contraction sending
$L_{\#}\mu$ to $S_{\#}\nu$. With $\varphi=\psi\circ L$, we have
\begin{equation}
T(x)=\nabla\varphi(x)=L\nabla\psi\left(  Lx\right)  ,\qquad h_{M}
-\varphi=(h_{I}-\psi)\circ L. \label{eq:matrixmap}
\end{equation}

\end{proposition}

\begin{proof}
\textbf{1}. Let $L=M^{1/2},$ $S=\operatorname{inv}\left(  L\right)  $. Apply
the two transformations to the source $\mu$, target $\nu$ respectively,
\[
\mu\left(  dx\right)  \mapsto\left(  L_{\#}\mu\right)  \left(  dz\right)
,\text{ }\nu\left(  dy\right)  \mapsto\left(  S_{\#}\nu\right)  \left(
dw\right)  .
\]
The measures $L_{\#}\mu$ and $S_{\#}\nu$ have positive continuous densities
$f_{\mu}(Sz)/\det L$ on $\mathbb{R}^{d}\ $and $(\det L)f_{\nu}(Lw)$ on the
open convex set $S\left(  \Omega\right)  $, respectively. The latter density
vanishes outside $S\left(  \Omega\right)  $. To apply
Theorem~\ref{theorem:ratio}, fix an arbitrary translation vector
$v\in\mathbb{R}^{d}$. For $L_{\#}\mu,S_{\#}\nu$, the ratio and set in $\left(
\ref{eq:region}\right)  $ are
\[
r_{v}(z)=\frac{f_{\mu}\left(  Sz\right)  }{\left(  \det L\right)  ^{2}f_{\nu
}\left(  L\left(  z-v\right)  \right)  }\text{, where }z-v\in S\left(
\Omega\right)  ,
\]
and
\[
E_{v}=\{z\in v+S\Omega:r_{v}(z)<1\}.
\]
To identify variables, write $z=Lx$. The argument of $f_{\nu}$ becomes
$L(z-v)=L^{2}x-Lv=Mx-Lv$. Thus we take $u=Lv$, or equivalently $v=Su$. Since
$L$ maps $S\left(  \Omega\right)  $ bijectively onto $\Omega$,
\[
z-v\in S\left(  \Omega\right)  \quad\Longleftrightarrow\quad Mx-u\in\Omega.
\]
On this domain $Sz=x$ and $\left(  \det L\right)  ^{2}=\det M$, so
\[
r_{v}(Lx)=\frac{f_{\mu}(x)}{(\det M)f_{\nu}(Mx-u)}=R_{M,u}(x).
\]
Combining the domain conditions, we have
\[
Lx\in E_{v}\quad\Longleftrightarrow\quad Mx-u\in\Omega\ \text{and}
\ R_{M,u}(x)<1\quad\Longleftrightarrow\quad x\in D_{M,u}.
\]
Thus the convexity assumptions imply that $E_{v}=LD_{M,u},$ and if
$d\geqslant2$ and $E_{v}\neq\varnothing$, then on $E_{v}$
\[
\frac{1}{1-r_{v}(z)^{1/(d-1)}}=\frac{1}{1-R_{M,u}(Sz)^{1/(d-1)}}
\]
is convex in $z$. Hence all conditions are verified and
Theorem~\ref{theorem:ratio} yields a contracting gradient $\nabla\psi$ of a
$C^{1}\left(  \mathbb{R}^{d}\right)  $ convex function that sends $L_{\#}\mu$
to $S_{\#}\nu$.

\textbf{2}. By Lemma \ref{lem:contraction-matrix}, $h_{I}-\psi$ is convex
because $\nabla\psi$ is $1$-Lipschitz. Let $\varphi=\psi\circ L$. Since
$L^{\mathsf{T}}=L$ and $L^{2}=M$, we have
\[
\nabla\varphi(x)=L^{\mathsf{T}}\nabla\psi(Lx)=L\nabla\psi(Lx)
\]
and $h_{I}(Lx)=h_{M}(x),$ proving $\left(  \ref{eq:matrixmap}\right)  $. It
follows that
\[
D^{2}\left(  h_{M}-\varphi\right)  =L^{\mathsf{T}}L-D^{2}\varphi
=L^{\mathsf{T}}L-L^{\mathsf{T}}D^{2}\psi L=L^{\mathsf{T}}D^{2}\left(
h_{I}-\psi\right)  L\geqslant0.
\]
Thus both $\varphi$ and $h_{M}-\varphi$ are convex. Let
\[
T=\nabla\varphi=L\circ\nabla\psi\circ L.
\]
Using $LS=I$ we obtain
\[
T_{\#}\mu=L_{\#}\left(  \nabla\psi\right)  _{\#}\left(  L_{\#}\mu\right)
=L_{\#}\left(  S_{\#}\nu\right)  =\left(  LS\right)  _{\#}\nu=\nu.
\]
Since $\mu$ has a density, $T$ represents the $\mu$-almost everywhere unique
monotone transport map. By $\left(  \ref{eq:matrixmap}\right)  $,
\[
\left\vert T\left(  x\right)  -T\left(  y\right)  \right\vert \leqslant
\left\Vert L\right\Vert \left\vert \nabla\psi(Lx)-\nabla\psi(Ly)\right\vert
\leqslant\left\Vert L\right\Vert ^{2}\left\vert x-y\right\vert =\lambda_{\max
}\left(  M\right)  \left\vert x-y\right\vert .
\]
By Rademacher's theorem, the derivative $DT=D^{2}\varphi$ exists
Lebesgue-almost everywhere. At every such point the gradients of $\varphi$ and
$h_{M}-\varphi$ are differentiable. For any $x$ where $\nabla\varphi$ is
differentiable and the $C^{1}$ convex function $F\in\left\{  \varphi
,h_{M}-\varphi\right\}  $, adding the supporting plane inequalities at $x$ and
$x+tv$ and dividing by $t^{2}$ yield
\[
v\cdot\frac{\nabla F(x+tv)-\nabla F(x)}{t}\geqslant0\text{ for }
t>0,\ v\in\mathbb{R}^{d}.
\]
Let $t\rightarrow0$, we have $v^{\mathsf{T}}DT(x)v\geqslant0$ for $F=\varphi$
and $v^{\mathsf{T}}(M-DT(x))v\geqslant0$ for $F=h_{M}-\varphi$. Thus
$0\leqslant DT(x)\leqslant M$.
\end{proof}

To specialize Proposition~\ref{proposition:matrixcriterion} to
Theorem~\ref{theorem:matrix}, we first determine the change of scale for the
roots. Fix $d\geqslant1$, $2p>d$, matrices $A,B>0$ and a pair $(\mu,\nu
)\in\mathcal{C}_{p}(A,B)$ with roots $P,Q$ and target domain $\Omega$ as in
$\left(  \ref{eq:laws}\right)  \left(  \ref{eq:potentials}\right)  $. For
matrix $M>0$, the density $(\det M)f_{\nu}(Mx)$ has mass one by the
pushforward under the map $x\mapsto y=Mx$. Its reciprocal $p$-th root on the
open convex set $\operatorname{inv}(M)\Omega$ is $(\det M)^{-1/p}Q(Mx)$. By
$\left(  \ref{eq:potentials}\right)  $,
\[
(\det M)^{-1/p}Q(Mx)-h_{(\det M)^{-1/p}MBM}(x)=(\det M)^{-1/p}(Q-h_{B})(Mx)
\]
is convex. To make the lower curvature matrix $(\det M)^{-1/p}MBM$ equal to
$A$, let
\[
M=\rho C
\]
where $C>0$ solves $CBC=A$ as in $\left(  \ref{eq:C}\right)  $ and $\rho>0$.
Then $MBM=\rho^{2}A$, so we require
\[
\rho^{2}=(\det M)^{1/p}=(\rho^{d}\det C)^{1/p}.
\]
It follows that $\rho^{2p-d}=\det C$. Since $2p>d$, the unique positive
solution is $\rho^{2p-d}=\left(  \det C\right)  ^{1/\left(  2p-d\right)  }$ as
in $\left(  \ref{eq:M}\right)  $, and
\begin{equation}
MBM=\rho^{2}A\text{ and }\det M=\rho^{d}\det C=\rho^{2p}. \label{eq:balance}
\end{equation}

For these $\rho,C,M$, the extremal pair $(\tau_{p,A},\tau_{p,B})$ as defined
by $\left(  \ref{eq:minimum}\right)  $ has roots with $a_{p}(B)=\rho^{2}
a_{p}(A)$. Indeed,
\[
h_{B}\left(  Mx\right)  =h_{MBM}\left(  x\right)  =\rho^{2}h_{A}\left(
x\right)  ,
\]
hence substituting $y=Mx$ into the definition $\left(  \ref{eq:minimum}
\right)  $ and integrating yield
\begin{align*}
\int_{\mathbb{R}^{d}}\left(  \rho^{2}a_{p}(A)+h_{B}\left(  y\right)  \right)
^{-p}dy &  =\int_{\mathbb{R}^{d}}\frac{\rho^{2p}}{\left(  \rho^{2}
a_{p}(A)+\rho^{2}h_{A}\left(  x\right)  \right)  ^{p}}dx\\
&  =\int_{\mathbb{R}^{d}}\left(  a_{p}(A)+h_{A}\left(  x\right)  \right)
^{-p}dx=1.
\end{align*}
The uniqueness of the normalization constant for Student distribution implies
$a_{p}(B)=\rho^{2}a_{p}(A).$ In particular,
\begin{equation}
P(x)=a_{p}(A)+h_{A}(x),\qquad Q(y)=\rho^{2}a_{p}(A)+h_{B}(y),\qquad
\Omega=\mathbb{R}^{d}.\label{eq:extrema}
\end{equation}
We now check that the same $M$ works for every pair in the
Theorem~\ref{theorem:matrix} and yields equality for $\left(  \ref{eq:extrema}
\right)  $.

\begin{proof}
[Proof of Theorem~\ref{theorem:matrix}]\textbf{1}. Take $d,p,A,B,\mu
,\nu,P,Q,\Omega$ as in Theorem~\ref{theorem:matrix} and $\rho,C,M$ as in
$\left(  \ref{eq:balance}\right)  $. Then $\rho^{-2}MBM=A.$ So the source root
$P$ and the new target root $\rho^{-2}Q(Mx)$ therefore define a pair in
$\mathcal{C}_{p}(A,A)$. For any $u\in\mathbb{R}^{d}$, with translation vector
$\operatorname{inv}(M)u$ the ratio in $\left(  \ref{eq:rootratio}\right)  $
equals $R_{M,u}$ as in $\left(  \ref{eq:RMu}\right)  $. In fact, using $(\det
M)^{-1/p}=\rho^{-2}$ and $M(x-\operatorname{inv}(M)u)=Mx-u$ we have, on
$Mx-u\in\Omega$, that
\[
\left(  \frac{\rho^{-2}Q(Mx-u)}{P(x)}\right)  ^{p}=\frac{P\left(  x\right)
^{-p}}{\rho^{2p}Q\left(  Mx-u\right)  ^{-p}}=\frac{f_{\mu}\left(  x\right)
}{\left(  \det M\right)  f_{\nu}\left(  Mx-u\right)  }.
\]
When $p\geqslant d-1$, we invoke Lemma~\ref{lemma:powers} to verify both
convexity conditions, thus the conclusion follows from
Proposition~\ref{proposition:matrixcriterion}. For the second case, we use
Proposition~\ref{proposition:onto}. In both cases the original densities are
continuous and positive on their open domains by $\left(  \ref{eq:potentials}
\right)  $. Proposition~\ref{proposition:matrixcriterion} shows that there is
a $C^{1}$ convex potential $\varphi$ so that $h_{M}-\varphi$ is convex and
both estimates in $\left(  \ref{eq:derivative}\right)  $ are satisfied.

\textbf{2}. For prove the bounds are achievable, choose source and target
measures with the roots $P,Q$ given by $\left(  \ref{eq:extrema}\right)  $. By
$\left(  \ref{eq:balance}\right)  $, $h_{B}(Mx)=\rho^{2}h_{A}(x)$, so
$Q(Mx)=\rho^{2}P(x)$. Using $(\det M)^{-1/p}=\rho^{-2}$, we have
\[
\frac{\det M}{Q(Mx)^{p}}=\frac{\rho^{2p}}{(\rho^{2}P(x))^{p}}=\frac
{1}{P(x)^{p}}.
\]
This indicates that the map $x\mapsto Mx$ transports $\tau_{p,A}$ to
$\tau_{p,B}$. The corresponding potential is $h_{M}$, hence $M=\nabla h_{M}$
is the monotone transport map, since $\tau_{p,A}$ has a density. The
derivative of the map equals $M$. For a unit eigenvector $v$ of $M$ with
eigenvalue $\lambda_{\max}(M)$, the quotient $\left\vert Mv\right\vert
/\left\vert v\right\vert $ equals $\lambda_{\max}(M)$. Both upper estimates in
$\left(  \ref{eq:derivative}\right)  $ are therefore attained.
\end{proof}

\section{Unequal powers}

\label{section:mixed}

The condition $p\leqslant q$ in Theorem~\ref{theorem:mixed} has two roles. It
allows us to bound the curvature of $P^{p/q}$, so that
Theorem~\ref{theorem:matrix} at power $q$ applies when $q\geqslant d-1$.

\subsection{Curvature under a change of power}

Fix $d\geqslant1$, $d/2<p\leqslant q$ and $A,B>0$. Writing $P^{-p}
=(P^{p/q})^{-q}$ leaves the source unchanged. When $p<q$, however, the
derivative of $t\mapsto t^{p/q}$ is unbounded near zero. We will show that
every source root is bounded below by the minimum $a_{p}(A)$ of the Student
root and the derivative at $a_{p}(A)$ yields the curvature factor in
\begin{equation}
\mathcal{C}_{p,q}(A,B)\subset\mathcal{C}_{q}(\alpha A,B)\text{ with }
\alpha=(p/q)a_{p}(A)^{p/q-1}.\label{eq:inclusion}
\end{equation}

Fix $d\geqslant1$, $2p>d$, $A>0$ and a source $\mu=P^{-p}dx\in\mathcal{S}
_{p}(A)$ of Section~\ref{section:sharpresults}. We claim that
\begin{equation}
P\left(  x\right)  \geqslant a_{p}(A)\text{ on }\mathbb{R}^{d}.
\label{eq:sourcefloor}
\end{equation}
At any $x_{0}\in\mathbb{R}^{d},$ the finite convex function $h_{A}\left(
x\right)  -P\left(  x\right)  $ has a supporting plane $\ell\left(  x\right)
\,$\ with contact at $x_{0}$. Let
\begin{equation}
V\left(  x\right)  =h_{A}\left(  x\right)  -\ell\left(  x\right)  ,\text{
}x\in\mathbb{R}^{d}. \label{eq:dominant-quadratic}
\end{equation}
Then $V\geqslant P$ on $\mathbb{R}^{d}$, $D^{2}V=A$ and $V(x_{0})=P(x_{0})$.
After completing square, we write $V$ $\ $in the form $V(x)=a+h_{A}(x-z)$,
where $z$ is the unique minimizer of $V$ and $a=V(z)\geqslant P(z)>0$. Since
$t\mapsto t^{-p}$ is decreasing on $(0,\infty)$, translating by $z$ and using
$\left(  \ref{eq:studentmass}\right)  $ we have
\[
1=\int_{\mathbb{R}^{d}}P^{-p}dx\geqslant\int_{\mathbb{R}^{d}}V^{-p}dx=\left(
\frac{a_{p}(A)}{a}\right)  ^{p-d/2}.
\]
Since $p-d/2>0$, we have $a_{p}\left(  A\right)  /a\leqslant1$. Since $a$ is
the minimum of $V$, we obtain
\[
P(x_{0})=V(x_{0})\geqslant a\geqslant a_{p}(A).
\]
Since $x_{0}$ is arbitrary, this proves $\left(  \ref{eq:sourcefloor}\right)
.$

\begin{proof}
[Proof of Theorem~\ref{theorem:mixed}]Let $d\geqslant1$, $d/2<p\leqslant q$,
$A,B>0$ and $(\mu,\nu)\in\mathcal{C}_{p,q}(A,B)$ with roots $P,Q$ as in
$\left(  \ref{eq:laws}\right)  \left(  \ref{eq:potentials}\right)  $.

\textbf{1}. We first prove $\left(  \ref{eq:inclusion}\right)  $ with $r=p/q$
and $\alpha=ra_{p}(A)^{r-1}$. The restriction $q\geqslant d-1$ enters only in
the application of Theorem~\ref{theorem:matrix}. For each $x_{0}\in
\mathbb{R}^{d}$, let $V$ be the quadratic function in $\left(
\ref{eq:dominant-quadratic}\right)  $ that dominates $P$ and touches it at
$x_{0}$. The function $t\mapsto t^{r}$ is increasing and concave on
$(0,\infty)$. Using $P\leqslant V$ and supergradient inequality of $t\mapsto
t^{r}$ at $t=V(x_{0})=P(x_{0})$, we obtain
\[
P(x)^{r}\leqslant V(x)^{r}\leqslant P(x_{0})^{r}+rP(x_{0})^{r-1}\left[
V(x)-P(x_{0})\right]  .
\]
Write $U_{x_{0}}(x)$ for the quadratic function on the right side. By $\left(
\ref{eq:sourcefloor}\right)  $ and $r-1\leqslant0$,
\[
D^{2}U_{x_{0}}=rP(x_{0})^{r-1}A\leqslant ra_{p}(A)^{r-1}A=\alpha A.
\]
Thus $h_{\alpha A}\left(  x\right)  -U_{x_{0}}\left(  x\right)  $ is convex
for each $x_{0}$. Since $U_{x_{0}}(x_{0})=P(x_{0})^{r}$, we now can write
\[
h_{\alpha A}(x)-P(x)^{r}=\sup_{x_{0}\in\mathbb{R}^{d}}\left[  h_{\alpha
A}(x)-U_{x_{0}}(x)\right]  .
\]
Since $(P^{r})^{-q}=P^{-p}$ and the target root $Q$ is unchanged, this proves
$\left(  \ref{eq:inclusion}\right)  $.

\textbf{2}. Now suppose $q\geqslant d-1$. The matrices $\alpha A,B$ are
positive definite and $2q\geqslant2p>d$, so Theorem~\ref{theorem:matrix}
applies to the pair $\alpha A,B$

Let $C>0$ be the solution of $CBC=A$ as in$\left(  \ref{eq:C}\right)  $
corresponding to the pair $A,$ $B$. Then the positive definite solution for
the pair $\alpha A,B$ is $\sqrt{\alpha}C$, since
\begin{equation}
(\sqrt{\alpha}C)B(\sqrt{\alpha}C)=\alpha CBC=\alpha A.
\label{eq:solution-CBCA}
\end{equation}
The solution $\sqrt{\alpha}C$ has determinant of $\alpha^{d/2}\det C$ and the
largest eigenvalue $\sqrt{\alpha}\lambda_{\max}(C)$. Now applying
Theorem~\ref{theorem:matrix} to the pair $\alpha A,B$ and using $\left(
\ref{eq:M}\right)  $ with $C$ there replaced with the solution of $\left(
\ref{eq:solution-CBCA}\right)  ,$ i.e. $\sqrt{\alpha}C,$ we obtain the
monotone transport map $T$ from $\mu$ to $\nu$ satisfying
\[
\operatorname{Lip}(T)\leqslant(\alpha^{d/2}\det C)^{1/(2q-d)}\sqrt{\alpha
}\lambda_{\max}(C)=\alpha^{q/(2q-d)}(\det C)^{1/(2q-d)}\lambda_{\max}(C).
\]
where the exponent of $\alpha$ is $d/(2(2q-d))+1/2=q/(2q-d)$. All factors
depend only on $d,p,q,A,B$. Since the pair $(\mu,\nu)\in\mathcal{C}
_{p,q}(A,B)$ was arbitrary, this proves the desired conclusion. For $p=q,$ we
recover $\left(  \ref{eq:derivative}\right)  $ since $\alpha=1$.
\end{proof}

\section{Acknowledgement}
In the preparation of the article, the author used AI to do literature search, provide computation and proof assistance. The author takes full responsibility for the content of this article.

\bibliographystyle{plain}
\bibliography{main}
\end{document}